\documentclass[]{interact}
\usepackage{geometry}
\usepackage{epstopdf}
\usepackage[caption=false]{subfig}
\usepackage{soul}
\usepackage{setspace}
\usepackage{tikz-cd}
\usepackage{tikz}
\usepackage{hyperref}
\usepackage{bm}
\usepackage{MnSymbol}
\usepackage{soul}
\usepackage{setspace}
\usepackage{tikz-cd}
\usepackage{tikz}
\usepackage{hyperref}
\usepackage[backend=biber,backref=true]{biblatex} 
\usepackage{comment}

\theoremstyle{plain}
\newtheorem{theorem}{Theorem}[section]
\newtheorem{lemma}[theorem]{Lemma}

\newtheorem{proposition}[theorem]{Proposition}

\theoremstyle{definition}
\newtheorem{definition}[theorem]{Definition}

\theoremstyle{remark}
\newtheorem{remark}{Remark}

\begin{document}


\title{Mass in Gauduchon and Hermitian geometry}
\author{
\name{Partha Ghosh}
}
\newcommand{\Addresses}{{
  \bigskip
  \footnotesize

  \textsc{Sorbonne Université, IMJ-PRG, F-75005 Paris, France}\par\nopagebreak
  \textit{E-mail address}: \texttt{Partha.Ghosh@imj-prg.fr}
}}
\maketitle
\begin{abstract}
We derive an explicit formula for the ADM mass of asymptotically locally Euclidean (ALE) Gauduchon metrics. The formula expresses the mass in terms of the total Chern scalar curvature and topological data associated with the underlying complex structure, extending a result of Hein and LeBrun \cite{HeinLebrun} in the K\"ahler ALE case. The proof of this formula involves an adaptation of Witten's \cite{Witten} proof of the positive mass conjecture for spin manifolds to the spin$^\mathbb C$ setting. Using this formula we prove the positive mass conjecture and a Penrose type inequality first for asymptotically Euclidean (AE) Gauduchon metrics and ultimately for asymptotically Euclidean (AE) Hermitian metrics.
\end{abstract}
\tableofcontents
\section{Introduction}
\begin{definition}\label{ALE}
    An $n$-dimensional complete Riemannian manifold $(M,g)$ is said to be \textit{asymptotically locally Euclidean} (ALE) of order $\tau>0,$ if there exists a compact subset $K\subset M$ such that $M\setminus K$ has coordinates at infinity; namely there are $R>0,$ a finite group $\Gamma\subset O(n)$ acting freely on $\mathbb{R}^n\setminus \overline{B_R(0)},$ and a $C^\infty$-diffeomorphism $\mathcal{X}:M\setminus K\rightarrow \big(\mathbb{R}^n\setminus\overline{B_R(0)}\big)/\Gamma $ such that $\phi=\mathcal{X}^{-1}\circ  \pi$ satisfies ($\pi$ is the natural projection $\pi:\mathbb{R}^n\rightarrow \mathbb{R}^n/\Gamma$)
    \begin{align*}
        (\phi^*g)_{ij}(x)=\delta_{ij}+a_{ij}(x)\hspace{1 ex}\text{  for }x\in \mathbb{R}^n\setminus\overline{B_R(0)}
    \end{align*}
    where $a_{ij}\in C^{1,\alpha}_{-\tau}$ for some $\alpha\in(0,1)$. 
\end{definition}
Here the weighted H\"older spaces $C^{k,\alpha}_{-\tau}$ consist of $C^{k,\alpha}$ functions such that 
\begin{align*}
    \Big(\sum_{j=0}^k |x|^j |\nabla^j_{\text{Euc}}f(x)|\Big)+|x|^{k+\alpha}[\nabla^k_{\text{Euc}}f]_{C^{0,\alpha}\big(B_{|x|/10}(x)\big)}=O\big(|x|^{-\tau}\big)
\end{align*}
Here $\nabla_{\text{Euc}}$ denotes the standard Euclidean connection. The definition is naturally extended to tensor fields, and the resulting $C^{k,\alpha}_{-\tau}$ spaces become Banach spaces when equipped with the obvious weighted analogs of the usual H\"older norms.\par 
From now on we will write $r$ for $|x|$, where $x$ denote the coordinate at the \textit{infinity} $M_\infty:=M\setminus K$ as described in the definition above. Throughout this article, the real dimension of any ALE manifold would be taken to be $n\geq 6$ unless specified otherwise. For any such ALE metric there is an intrinsic quantity defined at the ``infinity" of the manifold, namely the ADM mass \cite{ADM}.
\begin{definition}\label{mass}
    Let $(M,g)$ be an $n$-dimensional ALE manifold of order $\tau>\frac{n-2}{2}$ and with integrable scalar curvature. Then the ADM mass of $(M,g)$ is defined as 
    \begin{align}
        \mathfrak{m}(M,g):=\lim_{r\longrightarrow\infty}\frac{\mathbf{\Gamma}(\frac{n}{2})}{4(n-1)\pi^{\frac{n}{2}}}\int_{S_r/\Gamma}\big(\partial_i(\phi^*g)_{ij}(x)-\partial_j(\phi^*g)_{ii}(x)\big)\partial_j \righthalfcup dx
    \end{align}
\end{definition}
where $\phi$ is as in definition \ref{ALE}, $S_r$  is the Euclidean coordinate sphere of radius $r$. Bartnik \cite{Bartnik} and Chru{\'s}ciel \cite{Chruciel} independently discovered that the ADM mass is well defined, i.e., it is independent of the choice of coordinates at infinity for $\tau>\frac{n-2}{2}$.\par
The definition of ADM mass originates in general relativity \cite{ADM}. In physics, for dimension $n=3$, the ADM mass has a physical interpretation as the “apparent mass” inferred from the strength of the gravitational field far from an isolated source. The celebrated positive mass conjecture says that for any AE ($\Gamma=\{1\}$) metric with non-negative scalar curvature, the mass is non-negative:
\begin{align*}
    s(M,g)\geq 0\Rightarrow \mathfrak{m}(M,g)\geq 0
\end{align*}
and moreover the equality happens iff $(M,g)$ is the Euclidean space.\par 
The first proof of this conjecture was given by Schoen--Yau \cite{ScYau1, ScYau2} in dimensions $n\leq 7$. Soon after, Witten \cite{Witten} gave a proof in all dimensions for spin manifolds. The conjecture was also thought to be true in the ALE case, however LeBrun \cite{Counter} showed that indeed mass can be negative in the ALE case, by constructing explicit counter examples for scalar-flat ALE K\"ahler metrics with negative mass. LeBrun's counter examples raised another question: why exactly is the mass negative in these cases? The clarification came almost three decades later. In a beautiful paper, Hein--LeBrun \cite{HeinLebrun} derived an explicit formula of the ADM mass of an ALE K\"ahler metric in terms of the total scalar curvature and a topological term involving first Chern class of the almost complex structure. In LeBrun's counterexamples, the scalar curvature is always zero and the topological term is negative leading to a negative mass. Using the explicit formula for mass, Hein--LeBrun also proved the positive mass conjecture for AE K\"ahler manifolds.\par 
Recently the author \cite{Partha} obtained an explicit formula of the mass of an ALE almost K\"ahler metric in terms of the total Hermitian scalar curvature and a topological term involving first Chern class of the almost complex structure. Moreover using the formula, the author also proved the positive mass conjecture for almost K\"ahler AE four manifolds. The proof of this mass formula uses gauge theory instead of complex geometry. Similar gauge theoretic input would also be used in this article.
\begin{definition}\label{almost kahler}
    An almost K\"ahler manifold is an almost-Hermitian manifold $(M,g,J)$ whose fundamental two form $\omega(v_1,v_2)=g(Jv_1, v_2)$ is closed.
\end{definition}
In the definition $g$ is the Riemannian metric, it preserves the almost complex structure $J$. $\omega$ not only being closed but parallel would imply that $J$ is integrable and the metric is K\"ahler. One obvious question arises: can we derive any other mass formula relaxing the K\"ahler condition? In the almost K\"ahler case, $J$ being integrable is relaxed. What if we let $J$ be integrable and relax the condition $\omega$ being closed? One such case is a \textit{Gauduchon} metric.
\begin{definition}\label{Gauduchon}
    A Hermitian manifold $(M,g,J)$ of dimension $n=2m$ is Gauduchon if 
    \begin{align*}
        \partial\bar\partial\omega^{m-1}=0\Longleftrightarrow dd^c\omega^{m-1}=0
    \end{align*}
    or equivalently the Lee form $\theta:=\Lambda (d\omega)$ is co-closed:
    \begin{align*}
        d^*\theta=0
    \end{align*}
\end{definition}
Here $\Lambda$ denotes the contraction by $\omega$.\par 
Another reason to look at the Gauduchon metric is the following. In the K\"ahler case the mass can be thought of as the error in the formula for the total scalar curvature in the compact case \cite{HeinLebrun}:
\begin{align}\label{Kahler mass}
    \frac{4\pi^m(2m-1)}{(m-1)!}\mathfrak{m}(M,g)=\int_M s \,d\mathrm{v}_g-\frac{4\pi}{(m-1)!}\langle\iota^{-1}c_1(M,J),[\omega]^{m-1}\rangle
\end{align}
Here $\iota:H^2_c(M)\rightarrow H^2(M)$ is the natural map induced by the inclusion of compactly supported forms into all differential forms, and in the ALE setting, this map is an isomorphism. $c_1(M,J)$ is the first Chern class of the complex structure and $\langle\,,\,\rangle$ is the pairing between $H^2_c(M)$ and $H^{2m-2}(M)$ using the Poincaré duality: $H^2_c(M)\cong [H^{2m-2}]^*$.\par 
When $M$ is compact the right hand side of equation \eqref{Kahler mass} is zero, in the ALE case it is the ADM mass up to a constant. There is a similar formula in the almost K\"ahler case where the scalar curvature $s$ is replaced by $s+\frac{1}{2}|\nabla\omega|^2$. In the compact case it is known as Blair's formula \cite{Blair}. In the almost K\"ahler ALE case the ADM mass is exactly the error in the Blair's formula up to a constant \cite{Partha}.
\begin{align}
    \frac{4\pi^m(2m-1)}{(m-1)!}\mathfrak{m}(M,g)=\int_M \big(s+\frac{1}{2}|\nabla\omega|^2\big) \,d\mathrm{v}_g-\frac{4\pi}{(m-1)!}\langle\iota^{-1}c_1(M,J),[\omega]^{m-1}\rangle
\end{align}
In the realm of compact almost Hermitian geometry, there is another such formula for Gauduchon metrics:
\begin{align}\label{Gauduchon formula}
    \int_M\big(s+\frac{1}{2}|d\omega|^2\big) \,d\mathrm{v}_g-\frac{4\pi}{(m-1)!}\langle c_1^{BC}(M,J),[\omega^{m-1}]_A\rangle=0
\end{align}
Here $c_1^{BC}(M,J)$ is the first Bott--Chern class of $K_M^{-1}$ and $[\omega^{m-1}]_A$ is the Aeppli cohomology class of $\omega^{m-1}$. The inner product is the canonical pairing between $H^{1,1}_{BC}(M)$ and $H^{m-1,m-1}_A(M)$. A natural question arises: in the ALE case, is the ADM mass the error in this formula up to a constant? We prove that this is indeed the case.
\begin{theorem}\label{Gauduchon}
    Let $(M,g,J)$ be a Gauduchon ALE metric of complex dimension $m\geq 3$, of order $\tau>m-1$ and with $s\in L^1, |d\omega|=O(r^{-\eta}),\eta>m$ as $r\rightarrow\infty$. Then we have
    \begin{align}\label{formula Gauduchon}
        \frac{4\pi^m(2m-1)}{(m-1)!}\mathfrak{m}(M,g)=\int_M\big(s+\frac{1}{2}|d\omega|^2\big) \,d\mathrm{v}_g-\frac{4\pi}{(m-1)!}\langle \iota^{-1}c_1^{BC}(M,J),[\omega^{m-1}]_A\rangle
    \end{align}
\end{theorem}
Here $\iota$ again denotes the inclusion of compactly supported forms into all differential forms: $\iota:H^{1,1}_{BC,c}(M)\rightarrow H^{1,1}_{BC}(M)$, which is again an isomorphism for the ALE cases we consider (see lemma~\ref{lem:iota} in \S{2}). The bracket is the canonical pairing between $H^{1,1}_{BC,c}$ and $H^{m-1,m-1}_A(M)$. Using this formula \eqref{formula Gauduchon}, we are able to prove the positive mass conjecture and a Penrose type inequality for AE Gauduchon metrics.
\begin{theorem}[Positive mass theorem for Gauduchon metrics]\label{PMT Gauduchon} Let $(M,g,J)$ be a Gauduchon AE metric of complex dimension $m\geq 3$, of order $\tau>m-1$ and with $s\in L^1,\, |d\omega|=O(r^{-\eta}),\eta>m$ as $r\rightarrow\infty$. Then 
\begin{align*}
    s\geq 0\,\,\Rightarrow\,\, \mathfrak{m}(M,g)\geq 0
\end{align*}
with equality iff $(M,g)$ is Euclidean space.
\end{theorem}
\begin{theorem}[Penrose inequality for Gauduchon metrics]\label{Penrose Gauduchon}
Let $(M,g,J)$ be a Gauduchon AE metric of complex dimension $m\geq 3$, of order $\tau>m-1$ with non-negative integrable scalar curvature: $s\geq 0, s\in L^1,\,|d\omega|=O(r^{-\eta}),\eta>m$ as $r\rightarrow\infty$. Then $(M,J)$ carries a canonical divisor $D$ that is expressed as a sum $\sum_j n_j D_j$ of compact complex hypersurfaces with positive integer coefficients, with the property that $\bigcup_j D_j\neq\emptyset$ whenever $(M,J)\neq \mathbb{C}^m$. We then have
\begin{align*}
    \mathfrak{m}(M,g)\geq \frac{(m-1)!}{(2m-1)\pi^{m-1}}\sum_j n_j\,\mathrm{ vol }(D_j)
\end{align*}
and equality holds if and only if $(M,g,J)$ is scalar-flat K\"ahler.
\end{theorem}
A major reason Gauduchon metrics are so useful is their relationship with Hermitian metrics. In the compact case, Gauduchon \cite{GauduchonMetric} proved that for any Hermitian metric, there exists a unique conformal change up to a constant factor, which makes the metric Gauduchon. Gauduchon's theorem does not apply directly to ALE Hermitian metrics, but we prove an adaptation of it which makes us able to use the steps to prove the mass formula for Gauduchon metrics to get a mass formula for Hermitian metrics.
\begin{theorem}\label{Gaudmetric}
Let $(M,g,J)$ be a Hermitian ALE manifold of complex dimension $m\geq 2$ of order $\tau=m-1+\epsilon_1,\epsilon_1>0$, with $|d\omega|=O(r^{-\eta}),\eta=m+\epsilon_2,\epsilon_2>0$. Then there exists a unique smooth function $v: M\to(0,\infty)$ with $v-1\in C^{1,\epsilon}_{-(m-1+\epsilon)}$ for any $\epsilon\in (0,\text{min}(\epsilon_1,\epsilon_2,\alpha))$ in the ALE chart, such that for $h:=v^{1/(m-1)}g,(M,h,J)$ is Gauduchon.
\end{theorem}
We call $h:=v^{1/(m-1)}g$ the \emph{normalised Gauduchon representative} of
the conformal class of $g$. Next write $v=u^2$. Thus $h=u^{2/(m-1)}g$ and $\omega_h^{m-1}=u^2\omega^{m-1}$. Now applying technique used to get the mass formula obtained in theorem~\ref{Gauduchon}, we can read off the mass of $g$ in terms of mass of $h$ and a term coming from the conformal factor $u$. In the right hand side of the formula we will also see a similar contribution from $u$ in the scalar curvature of $h$ which can be integrated by parts and in the limit $r\rightarrow\infty$, these two terms will cancel each other to produce a positive mass theorem and Penrose inequality for AE Hermitian metrics.
\begin{theorem}\label{thm:hermmass}
Let $(M,g,J)$ be a Hermitian ALE manifold of complex dimension $m\ge3$, of
order $\tau>m-1$, with $s\in L^1$ and $|d\omega|=O(r^{-\eta})$, $\eta>m$ as $r\rightarrow\infty$. Let
$h=u^{2/(m-1)}g$ be its normalised Gauduchon representative. Then
\begin{align}\label{eq:hermmass}
 &\frac{4\pi^m(2m-1)}{(m-1)!}\,\mathfrak m(M,g)\nonumber\\&=\int_M\Big(u^2\big(s+\tfrac12|d\omega|^2\big)+4|du|^2\Big)d\mathrm{v}_g
 -\frac{4\pi}{(m-1)!}\big\langle\iota^{-1}c_1^{BC}(M,J),[\omega_h^{m-1}]_A\big\rangle 
\end{align}
\end{theorem}
\begin{theorem}[Positive mass theorem for Hermitian metrics]\label{Hermitian PMT}
Let $(M,g,J)$ be a Hermitian AE manifold of complex dimension $m\ge3$, of
order $\tau>m-1$, with $s\in L^1$ and $|d\omega|=O(r^{-\eta})$, $\eta>m$ as $r\rightarrow\infty$. Then
\begin{align*}
    s\geq 0\Rightarrow\mathfrak{m}(M,g)\geq 0
\end{align*}
with equality iff $(M,g)$ is Euclidean space. 
\end{theorem}
\begin{theorem}[Penrose inequality for Hermitian metrics]\label{Hermitian Penrose}
Let $(M,g,J)$ be a Hermitian AE manifold of complex dimension $m\ge3$, of
order $\tau>m-1$ with non-negative integrable scalar curvature: $s\geq 0,s\in L^1$ and $|d\omega|=O(r^{-\eta})$, $\eta>m$ as $r\rightarrow\infty$. Let $h=u^{2/(m-1)}g$ be its normalised Gauduchon representative. Then $(M,J)$ carries a canonical divisor $D$ that is expressed as a sum $\sum_j n_j D_j$ of compact complex hypersurfaces with positive integer coefficients, with the property that $\bigcup_j D_j\neq\emptyset$ whenever $(M,J)\neq \mathbb{C}^m$. We then have
\begin{equation}\label{eq:hermpenrose}
 \mathfrak m(M,g)\ \ge\ \frac{(m-1)!}{(2m-1)\pi^{m-1}}\sum_jn_j\int_{D_j}u^2 dA_g 
\end{equation}
 where $dA_g$ is the volume form induced by $g$ and equality holds if and only if $(M,g,J)$ is scalar-flat K\"ahler and hence $u\equiv 1$.
\end{theorem}
\begin{remark}\label{rem:decay-domega}
		The ALE condition on the metric in definition \ref{ALE} says that $g$ is asymptotic to the flat metric, but it does not say anything about $J$. For a Hermitian manifold it is natural to ask that $J$ is asymptotic to a constant complex structure $J_0$ as well. This is exactly where the radial decay condition $|d\omega|=O(r^{-\eta}),\eta>m$ comes into play (see lemma \ref{lemma 2.4} for a detailed explanation of this). The condition $\eta>m$ also makes $|d\omega|^2$ integrable, which is an essential condition for all the mass formulae above to be well-defined.
\end{remark}
\begin{remark}\label{rem:examples}
	Let $m\ge3$. There are plenty of examples of ALE metrics which are Hermitian but not K\"ahler and also satisfy the hypothesis of our theorems above. One way to construct them for ALE K\"ahler metrics. Let $(M,g_0,J)$ be an ALE K\"ahler manifold of order $\tau>m-1$ with K\"ahler form $\omega_0$ and integrable scalar curvature $s_0$, for example $\mathbb{C}^m$ with the standard Euclidean metric. See \cite{Counter, Lock, Simanca, Joyce} for more examples. Now let $w>0$ be a smooth non-constant smooth function with $w-1\in C^{1,\alpha}_{-\tau}$ and $\Delta_{g_0}w\in L^1$, and put $g=w^{2/(m-1)}g_0$. This metric is Hermitian, and it is ALE of order $\tau$ in the same chart as $g_0$, because both terms in
	\begin{equation*}
		g_{ij}-\delta_{ij}=\bigl(w^{\frac{2}{m-1}}-1\bigr)\,\delta_{ij}+w^{\frac{2}{m-1}}\bigl((g_0)_{ij}-\delta_{ij}\bigr)
	\end{equation*}
	lie in $C^{1,\alpha}_{-\tau}$. Its fundamental form $\omega$ is not closed since $d\omega=d(w^{2/(m-1)})\wedge\omega_0\neq 0$. So $g$ is not K\"ahler. But $|d\omega|=O(r^{-\tau-1})$, and $\tau+1>m$. The scalar curvature of this metric $g$ is
	\begin{equation*}
		s=w^{-\frac{m+1}{m-1}}\Bigl(\tfrac{2(2m-1)}{m-1}\,\Delta_{g_0}w+s_0\,w\Bigr)
	\end{equation*} 
	The scalar curvature $s$ is integrable. Moreover, if $s_0\geq 0$ and $\Delta_{g_0}w\geq0$, we have $s\geq0$. One such example on $\mathbb C^m$ is $w=1+c(1+|z|^2)^{1-m}$ with $c>0$.
\end{remark}
\begin{remark}\label{rem:dimension-two}
	One major reason behind the success of the theory in complex dimensions $m\geq 3$ is that for ALE Gauduchon metrics of complex dimension $m\geq 3$, the complex structure is \textit{standard} at infinity; see lemma \ref{lemma 2.4}. As Hein--LeBrun \cite{HeinLebrun} correctly points out that this is not the case in dimension $m=2$ even when the metric is K\"ahler. However when the group at infinity is $\Gamma=1$, i.e. the metric is AE Hermitian, control of one more derivative of the metric, i.e., $g_{ij}-\delta_{ij}\in C^{2,\alpha}_{-\tau}$ and $\tau>1,\eta>2$ makes the complex structure standard at infinity and hence all the results about the positive mass theorem and Penrose inequality go through verbatim. The proof of the existence of the standard complex structure at infinity follows from the proof of proposition 3.3 in \cite{HeinLebrun}, \textit{mutatis mutandis}.
\end{remark}
This article is structured as follows. In \S\ref{2} we discuss spin geometry on Gauduchon and Hermitian metrics and prove the mass formula for ALE Gauduchon metrics as promised in theorem \ref{Gauduchon}. In \S\ref{3} we prove the positive mass theorem \ref{PMT Gauduchon} and the Penrose inequality \ref{Penrose Gauduchon} for AE Gauduchon metrics and finally the last section \S\ref{4} is dedicated to prove the positive mass theorem \ref{Hermitian PMT} and the Penrose inequality \ref{Hermitian Penrose} for AE Hermitian metrics.\par
\vspace{1 ex}
\textbf{Acknowledgments.} AI agents Opus 5.5 and 5.6 were used in the final stage of the preparation of this article for the following tasks. The first draft of this article had a stronger decay assumption on $\omega$ as part of the hypothesis in all the theorems. The author wanted to use the Hermitian condition and Schauder estimates to prove this stronger assumption using a weaker decay assumption. AI agents found the perfect set up to carry this out. The agents were also used to find an explicit example of the function $w$ in remark \ref{rem:examples} and to find the right references for results needed to carry out the proof of lemma \ref{lem:iota}. Lastly they were used to proof-read this article and correct minor mistakes, typos etc.\par 
The author thanks Olivier Biquard for many valuable discussions and for his encouragement. The idea about using a conformal scaling of the metric to get a mass formula of the original metric originated in another project. The author thanks Hans-Joachim Hein, Daheng Min and Ragini Singhal for valuable conversations on that project. This work was supported by European Union’s Horizon 2020 Europe research and innovation programme under the Marie Sklodowska-Curie grant agreement no 101034255.
\section{ADM mass and Witten's trick}\label{2}
We adapt Witten’s spectacular observation on computing the ADM mass of a spin manifold in terms of a harmonic spinor. We are on a Hermitian manifold $(M,g,J)$ which is not necessarily always spin but always spin$^{\mathbb{C}}.$ The adaptation of Witten's argument involves a careful choice of a connection and a harmonic spinor with respect to that connection.
\subsection{Dirac operator and identities in Gauduchon geometry}
The almost complex structure $J$ gives us a canonical choice of spin bundles:
\begin{align*}
    S_+=\bigoplus_{p=0}^m \Lambda^{0,2p} M,\hspace{4 ex} S_-=\bigoplus_{p=0}^{m-1} \Lambda^{0,2p+1} M
\end{align*}
To define a spin connection on $S=S_+\oplus S_-$, we need a unitary connection $A$ on $K^{-1}$. We call the corresponding Dirac operator $D_A$.\par
There is another intrinsic first order differential operator with the same index of $D_A$, which sends $S_+$ to $S_-$ and vice versa, namely the normalised \textit{Dolbeault} operator defined by $\sqrt{2}(\bar\partial+\bar\partial^*)$. Here $\bar\partial$ on the sections of $\Lambda^{0,p}M$ is defined as 
\begin{align*}
    \bar\partial\psi= (d\psi)^{(0,p+1)}
\end{align*} 
for any $(0,p)$-form $\psi$ and $\bar\partial^*$ is the Hermitian adjoint of $\bar\partial$.\par 
Define an almost complex structure $J$ (with abuse of notation) on $T^*M$ by 
\begin{align*}
    J\alpha (v_1)=-\alpha (Jv_1)
\end{align*}
Next define a three-form $d^c\omega=J(d\omega)$ by
\begin{align*}
    J(d\omega)(v_1,v_2,v_3)=-d\omega(Jv_1,Jv_2,Jv_3)
\end{align*}
Moreover define $(d^c\omega)^+$ to be the $((2,1)+(1,2))$-part and $(d^c\omega)^-$ to be the $((3,0)+(0,3))$-part. If $J$ is integrable we get $(d^c\omega)^-=0$.\par 
The \textit{Chern} connection $A^{\mathrm{Ch}}$ on $K^{-1}$ defines a Dirac operator. Gauduchon \cite{Gauduchon} (equation 3.6.2) showed that on an almost Hermitian manifold we have
\begin{align*}
    D_{A^{\mathrm{Ch}}}=\sqrt{2}(\bar\partial+\bar\partial^*)+\frac{1}{4}\mathrm{cl}((d^c\omega)^+)-\frac{1}{4}\mathrm{cl}((d^c\omega)^-)
\end{align*}
Thereafter on a Hermitian manifold for a unitary connection $A=A^{\mathrm{Ch}}+ia$, we get
\begin{align}\label{Dirac hermitian}
    D_A=\sqrt{2}(\bar\partial+\bar\partial^*)+\frac{1}{4}\mathrm{cl}((d^c\omega)^+)+\frac{1}{2}\mathrm{cl}(ia)
\end{align}
\begin{lemma}\label{Diracimp}
Let $(M,g,J)$ be a Hermitian manifold and take $a=\frac{1}{2}J\theta$. Then for $A_0=A^{\mathrm{Ch}}+ia$, $D_{A_0}\psi_0=0$; where $\psi_0\in\Omega^0$ to taken be to the constant section of $M\times\mathbb{C}$ which assigns $1\in\mathbb{C}$ to every point of $M$.
\end{lemma}
\begin{proof}
Equation 1.1.5 in \cite{Gauduchon} identifies the primitive part of $d\omega$.
\begin{align*}
    d\omega=(d\omega)_p+\frac{1}{(m-1)}\theta\wedge\omega
\end{align*}
where $(d\omega)_p$ denotes the primitive part of $d\omega$, i.e., its orthogonal projection onto the kernel of $\Lambda$. Applying $J$ on both sides gives us
\begin{align*}
    d^c\omega&=J(d\omega)_p+\frac{1}{(m-1)}J(\theta\wedge\omega)\\
    &=J(d\omega)_p+\frac{1}{(m-1)}J\theta\wedge J\omega\\
    &=J(d\omega)_p+\frac{1}{(m-1)}J\theta\wedge \omega
\end{align*}
Now using the Clifford identity 
\begin{align*}
    \mathrm{cl}(J\theta\wedge\omega)&=\mathrm{cl}(J\theta)\circ \mathrm{cl}(\omega)+\mathrm{cl}((J\theta)^\#\righthalfcup\omega)
\end{align*}
$(J\theta)^\#$ is the vector metric dual to $J\theta$ and $\righthalfcup$ denotes contraction with respect to a vector field. Now notice
\begin{align*}
    ((J\theta)^\#\righthalfcup\omega)(v_1)&=\omega((J\theta)^\#,v_1)\\
    &=\omega(J(\theta^\#),v_1)\\
    &=g(J^2(\theta^\#),v_1)\\
    &=-\theta(v_1)
\end{align*}
Hence, $(J\theta)^\#\righthalfcup\omega=-\theta$ and 
\begin{align*}
    &\mathrm{cl}(J\theta)\circ \mathrm{cl}(\omega)\psi_0+\mathrm{cl}((J\theta)^\#\righthalfcup\omega)\psi_0\\
    &=-im\,\mathrm{cl}(J\theta)\psi_0-\mathrm{cl}(\theta)\psi_0
\end{align*}
The Clifford action formula for a one-form $\alpha$ on a spinor $\psi$ is 
\begin{align}\label{formula one form}
    \mathrm{cl}(\alpha)\psi=\sqrt{2}(\alpha^{0,1}\wedge\psi-(\overline{\alpha^{1,0}})^{\#}\righthalfcup\psi)
\end{align}
Since the contraction of $\psi_0$ is zero we get
\begin{align*}
    \mathrm{cl}(J\theta)\psi_0=\sqrt{2}(J\theta)^{0,1}=\sqrt{2}i\theta^{0,1}=i\mathrm{cl}(\theta)\psi_0
\end{align*}
This gives us
\begin{align*}
    -im\,\mathrm{cl}(J\theta)\psi_0-\mathrm{cl}(\theta)\psi_0=-im\,\mathrm{cl}(J\theta)\psi_0+i\mathrm{cl}(J\theta)\psi_0=-i(m-1)\mathrm{cl}(J\theta)\psi_0
\end{align*}
The action of $J$ preserves the primitive parts. Hence $J(d\omega)_p$ is the primitive part of $d^c\omega$. The Clifford action of the primitive part of $d^c\omega$ on $\psi_0$ is trivial. To see this, let $\{dz^j\}_{j=1}^m$ be a local unitary coframe. Writing $\xi=J(d\omega)_p=\xi^{2,1}+\xi^{1,2}$,
we have
\[
\xi^{2,1}
=\frac12\sum_{j,k,\ell}\xi_{jk\bar\ell}\,
dz^j\wedge dz^k\wedge dz^{\bar \ell},
\qquad
\xi^{1,2}
=\frac12\sum_{j,k,\ell}\xi_{j\bar k\bar\ell}\,
dz^j\wedge d\bar z^k\wedge d\bar z^\ell
\]
Using the formula \ref{formula one form} for the Clifford action of a one-form, we obtain
\[
\mathrm{cl}(\xi^{2,1})\psi_0=0,
\qquad
\mathrm{cl}(\xi^{1,2})\psi_0
=-\sqrt2\sum_{j,\ell}
\xi_{j\bar j\bar\ell}\, d\bar z^\ell
\]
Since $\xi$ is primitive, $\Lambda\xi=0$, which
implies $\sum_j\xi_{j\bar j\bar\ell}=0$ for every
$\ell$. Therefore,
\[
\mathrm{cl}(J(d\omega)_p)\psi_0=0
\]
Combining everything we get
\begin{align*}
    D_{A_0}\psi_0&=\frac{1}{4}\mathrm{cl}(d^c\omega+iJ\theta)\psi_0\\
    &=\frac{1}{4}\mathrm{cl}\Big(\frac{J\theta\wedge\omega}{m-1}+iJ\theta\Big)\psi_0\\
    &=0\qedhere
\end{align*}
\end{proof}
Let $\nabla^{\mathrm{Ch}}$ denote the Chern connection on the holomorphic tangent bundle $T^{1,0}M$ and let $R^{\mathrm{Ch}}$ denote the curvature tensor of the Chern connection. Since $K^{-1}=$ det$(T^{1,0}M)$, we get
\begin{align*}
    F_{A^{\mathrm{Ch}}}=\mathrm{Tr}(R^{\mathrm{Ch}})
\end{align*}
Therefore 
\begin{align*}
    F_{A_0}=\mathrm{Tr}(R^{\mathrm{Ch}})+\frac{i}{2}d(J\theta)
\end{align*}
\begin{lemma}\label{norm1}
Let $(M,g,J)$ be a Hermitian manifold. Then we have
    \begin{align*}
        |\nabla_{A_0}\psi_0|^2=\frac{1}{8}|d\omega|^2+\frac{1}{4}|\theta|^2
    \end{align*}
\end{lemma}
\begin{proof}
    The Weitzenb\"ock formula gives us 
    \begin{align*}
        0=D_{A_0}^2\psi_0=\nabla^*_{A_0}\nabla_{A_0}\psi_0+\frac{s}{4}\psi_0+\frac{1}{2}\mathrm{cl}(F_{A_0})\psi_0
    \end{align*}
    Taking inner product with $\psi_0$ on both sides, we get
    \begin{align}\label{eq old}
        0=\langle\nabla^*_{A_0}\nabla_{A_0}\psi_0,\psi_0\rangle+\frac{s}{4}+\frac{1}{2}\langle \mathrm{cl}(F_{A_0})\psi_0,\psi_0\rangle 
    \end{align}
The Clifford action of the primitive part of $F_{A_0}$ takes $\Omega^0$ to forms orthogonal to $\Omega^0$. Hence, 
\begin{align*}
    \langle \mathrm{cl}(F_{A_0})\psi_0,\psi_0\rangle=\frac{1}{m}\Lambda(F_{A_0})\langle\mathrm{cl}(\omega)\psi_0,\psi_0\rangle=-i\Lambda(F_{A_0})
\end{align*}
Gauduchon calculated (equation 33 in \cite{Gad})
\begin{align}\label{Chern scalar curvature}
    i\Lambda(F_{A^{\mathrm{Ch}}})=i\Lambda(\mathrm{Tr}(R^{\mathrm{Ch}}))=\frac{1}{2}s-\frac{1}{2}d^*\theta+\frac{1}{4}|d\omega|^2
\end{align}
Now we calculate the other term $\frac{1}{2}\Lambda d(J\theta)$. Notice that
\begin{align*}
    (\theta^\#\righthalfcup\omega)(u)&=\omega(\theta^\#,u)\\
    &=g(J\theta^\#,u)\\
    &=(J\theta)(u)
\end{align*}
Therefore we have $\theta^\#\righthalfcup\omega=J\theta$. Using Cartan's magic formula, we get
\begin{align*}
    \mathcal{L}_{\theta^\#}\omega=d(\theta^\#\righthalfcup\omega)+\theta^\#\righthalfcup d\omega
\end{align*}
Applying $\Lambda$ on both sides leads us to
\begin{align*}
    \Lambda (dJ\theta)=\Lambda(\mathcal{L}_{\theta^\#}\omega)-\Lambda(\theta^\#\righthalfcup d\omega)
\end{align*}
We calculate the two terms separately. 
\begin{align*}
    \Lambda(\mathcal{L}_{\theta^\#}\omega)\frac{\omega^m}{m!}&=\frac{(\mathcal{L}_{\theta^\#}\omega)\wedge\omega^{m-1}}{(m-1)!}\\
    &=\mathcal{L}_{\theta^\#}\Big(\frac{\omega^m}{m!}\Big)\\
    &=(\mathrm{div}\,\theta^\#)\,\frac{\omega^m}{m!}\\
    &=-(d^*\theta)\,\frac{\omega^m}{m!}
\end{align*}
For the second term we use the identity $[\Lambda,\theta^\#\righthalfcup]=0$ on an almost Hermitian manifold to deduce
\begin{align*}
    \Lambda(\theta^\#\righthalfcup d\omega)&=\theta^\#\righthalfcup(\Lambda d\omega)\\
    &=\theta^\#\righthalfcup \theta\\
    &=|\theta|^2
\end{align*}
Thereafter we have
\begin{align*}
    \Lambda(d J\theta)=-d^*\theta-|\theta|^2
\end{align*}
and 
\begin{align*}
    i\Lambda (F_{A_0})&=i\Lambda(F_{A^{\mathrm{Ch}}})-\frac{1}{2}\Lambda(dJ\theta)\\
    &=\frac{1}{2}s-\frac{1}{2}d^*\theta+\frac{1}{4}|d\omega|^2+\frac{1}{2}d^*\theta+\frac{1}{2}|\theta|^2\\
    &=\frac{1}{2}s+\frac{1}{4}|d\omega|^2+\frac{1}{2}|\theta|^2
\end{align*}
Coming back to equation \eqref{eq old} we get
\begin{align*}
    0&=\langle\nabla^*_{A_0}\nabla_{A_0}\psi_0,\psi_0\rangle+\frac{s}{4}+\frac{1}{2}\langle \mathrm{cl}(F_{A_0})\psi_0,\psi_0\rangle\\
    &=\frac{1}{2}\Delta|\psi_0|^2+|\nabla_{A_0}\psi_0|^2+\frac{s}{4}-\frac{i}{2}\Lambda(F_{A_0})\\
    &=|\nabla_{A_0}\psi_0|^2-\frac{1}{8}|d\omega|^2-\frac{1}{4}|\theta|^2
\end{align*}
Therefore, the lemma follows.
\end{proof}
\subsection{The mass formula} 
Before we prove the mass formula \eqref{formula Gauduchon}, we need three lemmas and a proposition. We take a local orthonormal frame $(e_1,\dots,e_n)$, parallel at an arbitrary point $p\in M.$ The dual co-frame is given by $(e^1,\dots,e^n)$. We borrow the first lemma from \cite{Partha}.
\begin{lemma}\label{lemma 1}
    Let $N\subset M$ be any bounded subset of $M$ with $\partial N$ smooth. Then for any $\varphi\in\Gamma(S),$ we have
    \begin{align*}
        \int_N\big(|\nabla_A\varphi|^2-|D_A\varphi|^2+\frac{s}{4}|\varphi|^2+\frac{1}{2}\langle \mathrm{cl}(F_A)\varphi,\varphi\rangle\big)\hspace{0.5 ex}d\mathrm{v}_g=\int_{\partial N} \sum_{i=1}^n \langle\varphi,L_i\varphi\rangle * e^i
    \end{align*}
    where $L_i=\sum_{j=1}^n\big(\delta_{ij}+\mathrm{cl}(e_i)  \mathrm{cl}(e_j)\big)\nabla_j$. 
\end{lemma}
\begin{proof} We make the following calculations.
    \begin{align*}
        -|D_A\varphi|^2&=\sum_{i,j=1}^n\langle-\mathrm{cl}(e_i)\nabla_i\varphi,\mathrm{cl}(e_j)\nabla_j\varphi\rangle\\
        &=\sum_{i,j=1}^n\langle\nabla_i\varphi,\mathrm{cl}(e_i)  \mathrm{cl}(e_j)\nabla_j\varphi\rangle\\
        &=\sum_{i,j=1}^n\nabla_i\langle\varphi,\mathrm{cl}(e_i)  \mathrm{cl}(e_j)\nabla_j\varphi\rangle-\langle\varphi,D_A^2\varphi\rangle
    \end{align*}
    and 
    \begin{align*}
        |\nabla_A\varphi|^2&=\sum_{i=1}^n\langle\nabla_i\varphi,\nabla_i\varphi\rangle\\
        &=\sum_{i=1}^n\nabla_i\langle\varphi,\nabla_i\varphi\rangle-\sum_{i=1}^n\langle\varphi,\nabla_i\nabla_i\varphi\rangle\\
        &=\sum_{i=1}^n\nabla_i\langle\varphi,\nabla_i\varphi\rangle+\langle\varphi,\nabla_A^*\nabla_A\varphi\rangle
    \end{align*}
Finally we complement these calculations above with the Weitzenb\"ock formula
\begin{align*}
    D_A^2=\nabla_A^*\nabla_A+\frac{s}{4}+\frac{1}{2}\mathrm{cl}(F_A)
\end{align*}
and the divergence theorem to finish the proof.
\end{proof}
The second lemma assigns holomorphic coordinates at infinity and is essentially due to Hein--LeBrun (lemmas 1.1, 1.2, 1.3 in \cite{HeinLebrun}).
\begin{lemma}\label{lemma 2.4}
    Let $(M,g,J)$ be an ALE Hermitian metric of order $\tau=m-1+\epsilon_1,\epsilon_1>0$ such that 
\begin{align*}
    |d\omega|=O(r^{-\eta}),\eta=m+\epsilon_2,\epsilon_2>0\,\,\,\, \text{ as } r\rightarrow\infty
\end{align*} Then there are asymptotic complex coordinates $(z^1,\cdots,z^m)$ on the universal cover $\tilde{M}_\infty$ of the end, in which the complex structure $J$ becomes the standard one on $\mathbb C^m$, and in which the metric has fall-off
    \begin{align*}
        g_{jk}=\delta_{jk}+O\big(r^{-(m-1+\epsilon)}\big),\, | g_{jk,l}|=O\big(r^{-(m+\epsilon)}\big)\,\text{as }r\rightarrow\infty
    \end{align*}
    for any $\epsilon\in (0,$ min$(\epsilon_1,\epsilon_2,\alpha))$.
\end{lemma}
\begin{proof}
When the ALE metric is not only Hermitian but also K\"ahler, Hein--LeBrun \cite{HeinLebrun} proved the existence of asymptotic complex coordinates in three steps. The three steps are lemmas 1.1, 1.2 and 1.3 in their article. The important observation is that the proofs of these three lemmas do not need the K\"ahler condition but only need an extra decay assumption on $\nabla J$, which comes from the decay assumption on $d\omega$ mentioned in the statement of this lemma since we have the following identity (see equation (5) in \cite{Ilka}):
\begin{align}
    2g(\nabla_{v_1} J(v_2),v_3)=d\omega(v_1,v_2,v_3)-d\omega(v_1,Jv_2,Jv_3)\label{hermitian}
\end{align}
which implies 
\begin{align*}
    |\nabla J|\leq C|d\omega|
\end{align*}
The lemmas extend directly in our set up, \textit{mutatis mutandis} to yield the statement of this lemma. Instead of re-writing all the details, we urge the reader to go through the three lemmas in Hein and LeBrun's paper \cite{HeinLebrun}. Here we explain the modifications required to their proofs.\par 
First, the use of ``\(\nabla J=0\)" in lemma 1.1 is replaced by the decay assumption on \(d\omega\), which in turn gives us
\begin{align*}
    |\nabla J|=O(r^{-m-\epsilon_2})\,\,\,\,\text{ as }r\rightarrow\infty
\end{align*}
This decay is enough to get through the rest of the proof without any issue. Lemma 1.2 in \cite{HeinLebrun} is complex-analytic and hence applies without any modification. Then we arrive at lemma 1.3. The only place in the proof of this lemma where the K\"ahler condition was used is: ``\textit{real and imaginary parts $x^j:=\Psi^* x^j$ are harmonic functions with respect to the K\"ahler metric $g$}" and they used this to get $\Delta_{\bar g} f^j$ to be compactly supported. The rest of the proof only relies on the two lemmas proved before and the fact that the ALE metric is Hermitian. To avoid any confusion, we will use the same notations used by Hein--LeBrun \cite{HeinLebrun} (without defining them again). In our Hermitian setting, the holomorphic coordinate functions instead satisfy
\[
\Delta_gx^j=-\langle\theta,dx^j\rangle_g\,\,\,\, [\text{see equation 25 in \cite{Gad}}]
\]
Consequently, \(\Delta_{\bar g}f^j\) need not be compactly supported. However, if we can show that
\[
\langle\theta,dx^j\rangle_g
\in C^{0,\epsilon}_{-m-\epsilon}
\]
then the cutoff functions will satisfy
\[
\Delta_{\bar g}f^j\in C^{0,\epsilon}_{-m-\epsilon}
\]
The weighted Laplacian isomorphism used by Hein--LeBrun then provides corrections \(v^j\in C^{2,\epsilon}_{2-m-\epsilon}\) satisfying
\[
\Delta_{\bar g}v^j=\Delta_{\bar g}f^j
\]
Hence \(y^j=f^j-v^j\) are globally \(\bar g\)-harmonic. Although the corrections \(v^j\) decay more slowly than in the K\"ahler case, they belong to the same weighted space as the corrections \(u^j\) constructed from the original ALE coordinates. Therefore the rest of the proof proceeds without any other issue. So, all we need to show is that $\langle\theta,dx^j\rangle_g\in C^{0,\epsilon}_{-m-\epsilon}$. The rest of the proof essentially does that.\par 
The strategy is to show that both $\theta$ and $dx^j$ live in suitable H\"older spaces and then a weighted product rule for H\"older spaces would give us what we need. Notice that the hypothesis on $d\omega$ only gives pointwise bound on $\theta$, and nothing is assumed about its derivatives. So we cannot read off a H\"older bound for $\theta$ directly. The idea is to use the Hermitian condition to get some decay information about derivatives of $\theta$. Here's a pictorial view of the strategy. 
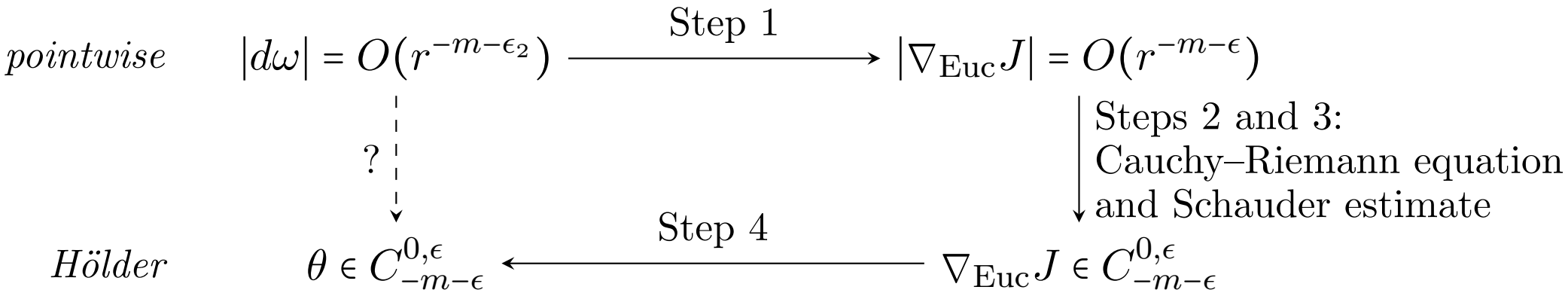
\begin{center}
\begin{tikzpicture}[>=stealth]
  \node (a) at (0,0)      {$|d\omega|=O(r^{-m-\epsilon_2})$};
  \node (b) at (6,0)      {$|\nabla_{\mathrm{Euc}}J|=O(r^{-m-\epsilon})$};
  \node (c) at (6,-1.8)   {$\nabla_{\mathrm{Euc}}J\in C^{0,\epsilon}_{-m-\epsilon}$};
  \node (d) at (0,-1.8)   {$\theta\in C^{0,\epsilon}_{-m-\epsilon}$};
  \draw[->] (a) -- node[above,font=\small] {Step 1} (b);
  \draw[->] (b) -- node[right,align=left,font=\small] {Steps 2 and 3:\\ Cauchy--Riemann equation\\ and Schauder estimate} (c);
  \draw[->] (c) -- node[above,font=\small] {Step 4} (d);
  \draw[->,dashed] (a) -- node[left,font=\small] {?} (d);
  \node[left,font=\small\itshape] at (-1.9,0)    {pointwise};
  \node[left,font=\small\itshape] at (-1.9,-1.8) {H\"older};
\end{tikzpicture}
\end{center}
The vertical arrow on the right is the core of the proof. An integrable $J$ that is compatible with $g$ satisfies a Cauchy--Riemann equation whose error term contains $g$ and $\nabla_{\mathrm{Euc}}g$, but no derivative of $J$ and since $g$ is controlled in $C^{1,\alpha}$, elliptic regularity gives us the H\"older bound for $\nabla_{\mathrm{Euc}}J$. As explained in the picture above, the proof has four steps. Before we get into the details of the proof, we discuss two ideas which will be used in the proof. These are standard and appears in \S1 in Bartnik's article \cite{Bartnik}. We still give a brief explanation with readers' benefit in mind.\par 
\underline{\emph{Use of scaling to convert local 
estimates into global estimates.}} Let $p$ be a point at infinity with $|p|=r$ large. Put $\varrho=r/5$ and define $u_\varrho(y):=u(p+\varrho y)$ for $y\in B_1$, see figure~\ref{fig:rescaling}. On $B_\varrho(p)$ the radius stays between $\frac45r$ and $\frac65r$, and each derivative in $y$ produces an extra factor of $\varrho$. Therefore by definition~\ref{ALE}, we get
\begin{equation}\label{eq:rescaling}
  u\in C^{k,\epsilon}_\beta
  \quad\Longleftrightarrow\quad
  \|u_\varrho\|_{C^{k,\epsilon}(B_1)}\le Cr^\beta\ \text{ with $C$ independent of $p$}
\end{equation}
This is how one can reduce the weighted estimates to local ones (The balls in definition~\ref{ALE} correspond to $B_{1/2}$ instead of $B_1$. This only changes $C$, because for points at distance comparable to $r$, the H\"older quotient is bounded by the supremum.)

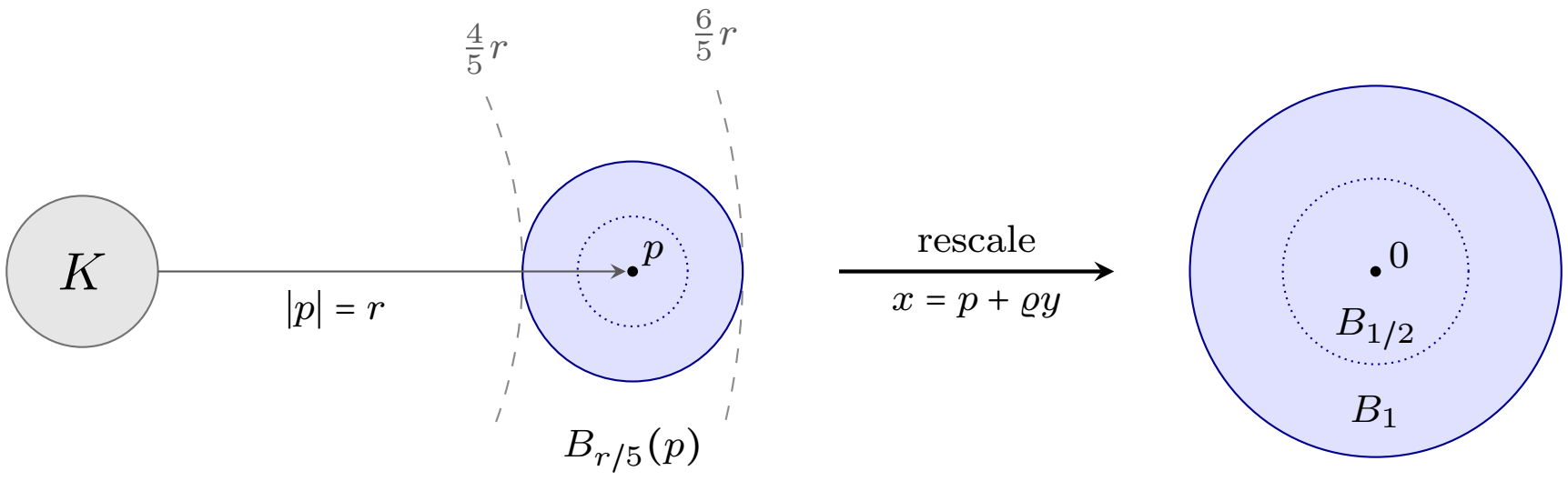
\begin{figure}[ht]
\centering
\begin{tikzpicture}[>=stealth]
  \fill[black!10] (0,0) circle (0.55);
  \draw[black!55] (0,0) circle (0.55);
  \node at (0,0) {$K$};
  \draw[black!45,dashed] (-20:3.2) arc (-20:24:3.2);
  \draw[black!45,dashed] (-13:4.8) arc (-13:17:4.8);
  \node[black!65,font=\footnotesize,above] at (24:3.2) {$\frac45r$};
  \node[black!65,font=\footnotesize,above] at (17:4.8) {$\frac65r$};
  \fill[blue!12] (4,0) circle (0.8);
  \draw[blue!55!black] (4,0) circle (0.8);
  \draw[blue!55!black,densely dotted] (4,0) circle (0.4);
  \draw[->,black!65] (0.55,0) -- node[below,pos=0.38,font=\footnotesize,black] {$|p|=r$} (3.95,0);
  \fill (4,0) circle (1.1pt);
  \node[font=\footnotesize] at (4.15,0.13) {$p$};
  \node[font=\footnotesize] at (4,-1.3) {$B_{r/5}(p)$};
  \draw[->,thick] (5.5,0) -- node[above,font=\footnotesize] {rescale}
                             node[below,font=\footnotesize] {$x=p+\varrho y$} (7.5,0);
  \fill[blue!12] (9.4,0) circle (1.35);
  \draw[blue!55!black] (9.4,0) circle (1.35);
  \draw[blue!55!black,densely dotted] (9.4,0) circle (0.675);
  \fill (9.4,0) circle (1.1pt);
  \node[font=\footnotesize] at (9.57,0.12) {$0$};
  \node[font=\footnotesize] at (9.4,-0.42) {$B_{1/2}$};
  \node[font=\footnotesize] at (9.4,-1.02) {$B_1$};
\end{tikzpicture}
\caption{A ball of radius $r/5$ at distance $r$ is rescaled to the unit ball. A weighted estimate on the end is the same as an ordinary estimate on $B_1$ that is uniform in $p$.}
\label{fig:rescaling}
\end{figure}
Hence, now we can use estimates on a fixed ball at infinity to produce global weighted estimates. For instance,
$(uv)_\varrho=u_\varrho v_\varrho$ and
$\|u_\varrho v_\varrho\|_{C^{0,\epsilon}(B_1)}\le
\|u_\varrho\|_{C^{0,\epsilon}(B_1)}\,\|v_\varrho\|_{C^{0,\epsilon}(B_1)}$,
so we have the product rule for weighted H\"older spaces:
$C^{0,\epsilon}_\beta\cdot C^{0,\epsilon}_\gamma\subset C^{0,\epsilon}_{\beta+\gamma}$.\par 
If $u=O(r^\beta)$ and $\nabla_{\mathrm{Euc}}u=O(r^{\beta-1})$, then $u\in C^{0,\epsilon}_\beta$. The ALE definition~\ref{ALE} gives us $g_{ij}=\delta_{ij}+a_{ij}$ with $a_{ij}\in C^{1,\alpha}_{-\tau}$, where $\alpha>\epsilon$ and $\tau+1=m+\epsilon_1>m+\epsilon$. So the metric and its Christoffel symbols satisfy
\begin{equation}\label{eq:metric-hoelder}
  g_{ij},\ g^{ij},\ \sqrt{\det g}\ \in C^{0,\epsilon}_0,
  \qquad
  \partial_kg_{ij},\ \Gamma^k_{ij}\ \in C^{0,\epsilon}_{-m-\epsilon}
\end{equation}
\underline{\emph{Schauder estimate at infinity.}} Let $u$ be a smooth function on the end with $u=O(r^\beta)$ and
\begin{equation}\label{eq:schauder}
  \partial_i\bigl(\sqrt{\det g}\,g^{ij}\partial_ju\bigr)+c^i\partial_iu=\partial_iF^i+G
\end{equation}
where $c^i=O(r^{-1})$, $F^i\in C^{0,\epsilon}_{\beta-1}$ and $G=O(r^{\beta-2})$. Then $u\in C^{1,\epsilon}_\beta$. Indeed, on $B_1$ the function $u_\varrho$ solves
\begin{equation*}
  \partial_{y^i}\bigl((\sqrt{\det g}\,g^{ij})_\varrho\,\partial_{y^j}u_\varrho\bigr)+\varrho\,c^i_\varrho\,\partial_{y^i}u_\varrho
  =\partial_{y^i}\bigl(\varrho F^i_\varrho\bigr)+\varrho^2G_\varrho 
\end{equation*}
By \eqref{eq:rescaling} and \eqref{eq:metric-hoelder} the leading coefficients are uniformly elliptic in the sense of \cite{GT} and bounded in $C^{0,\epsilon}(B_1)$. Moreover the coefficients $\varrho\,c^i_\varrho$ are also bounded. The norms of $u_\varrho$ and $\varrho^2G_\varrho$ in $C^0(B_1)$ and of $\varrho F^i_\varrho$ in $C^{0,\epsilon}(B_1)$ are at most $Cr^\beta$. The interior Schauder estimate for equations in divergence form \cite[theorem~8.32]{GT} gives us $\|u_\varrho\|_{C^{1,\epsilon}(B_{1/2})}\le Cr^\beta$.\par 
Now we are ready to get into the four steps of the proof.\par 
\underline{\emph{Step 1: $J$ converges at infinity.}} In the ALE chart at infinity, we consider $J$ as a matrix valued function. By equation \eqref{hermitian}, we have $|\nabla J|\le C|d\omega|=O(r^{-m-\epsilon_2})$. Since $J$ is compatible with the ALE metric $g$, it is bounded at infinity and hence bounded globally. Equation \eqref{eq:metric-hoelder} gives $|\nabla_{\mathrm{Euc}}J|=O(r^{-m-\epsilon})$. Integrating along rays and along spheres as done in \cite{HeinLebrun}, we see that $J$ converges to a constant complex structure $J_0$ and we get
\begin{equation}\label{eq:J-pointwise}
  |J-J_0|=O(r^{1-m-\epsilon}),\qquad |\nabla_{\mathrm{Euc}}J|=O(r^{-m-\epsilon})
\end{equation}
In particular $J\in C^{0,\epsilon}_0$.\par 
\underline{\emph{Step 2: $J$ satisfies a Cauchy--Riemann equation.}} The Gray--Hervella \cite{GrayHarvella} description of Hermitian manifolds tells us that
\begin{equation}\label{eq:CR}
  \nabla_XJ+J\,\nabla_{JX}J=0\qquad\text{for every vector field }X
\end{equation}
In the ALE chart at infinity, equation \eqref{eq:CR} becomes
\begin{equation}\label{eq:CR-chart}
  dJ(X)+J\,dJ(JX)=E(X),\qquad E(X):=-[\Gamma(X),J]-J\,[\Gamma(JX),J]
\end{equation}
The left hand side of the equation above is the Cauchy--Riemann operator applied to $J$. The error term $E$ contains the Christoffel symbols, i.e. derivatives of $g$ but no derivative of $J$. So equation \eqref{eq:metric-hoelder} and $J\in C^{0,\epsilon}_0$ together give us: $E\in C^{0,\epsilon}_{-m-\epsilon}$.\par
\underline{\emph{Step 3: H\"older decay of $\nabla_{\mathrm{Euc}}J$.}} We apply $d^*$ to both sides of the equation \eqref{eq:CR-chart}. Let $(e_a)$ be a local orthonormal frame. Notice that for a function $f$ we have $\sum_a\nabla^2f(e_a,Je_a)=0$. This is because in a frame of the form $e_1,Je_1,\dots,e_m,Je_m$ the terms cancel in pairs, since the Hessian
is symmetric: $\nabla^2 f(X,Y)=\nabla^2 f(Y,X)$ and $J$ satisfies $g(JX,Y)=-g(X,JY), J^2=-1$. Therefore we get
\begin{equation*}
  d^*(df\circ J)=-\sum_a\nabla^2f(e_a,Je_a)-\sum_a df\bigl((\nabla_{e_a}J)e_a\bigr)=-df(V)
\end{equation*}
where $V:=\sum_a(\nabla_{e_a}J)e_a$. We also calculate: $d^*\bigl(J\,(dJ\circ J)\bigr)=-J\,dJ(V)-\sum_a dJ(e_a)\,dJ(Je_a)$. Thus equation \eqref{eq:CR-chart} gives us
\begin{equation}\label{eq:laplace-J}
  \Delta_gJ=d^*E+Q,\,\,\text{ where }\,\,Q=J\,dJ(V)+\sum_a dJ(e_a)\,dJ(Je_a)
\end{equation}
Each term of $Q$ is quadratic in first derivatives of $J$, so $Q=O(r^{-2m-2\epsilon})$ by step~1. In coordinates at infinity, equation \eqref{eq:laplace-J} is in the form of equation \eqref{eq:schauder} for the entries of $u=J-J_0$, with $\beta=1-m-\epsilon$ and
\begin{equation*}
  c^i=0,\qquad F^i=\sqrt{\det g}\,g^{ij}E(\partial_j)\in C^{0,\epsilon}_{\beta-1},\qquad G=-\sqrt{\det g}\,Q=O(r^{\beta-2})
\end{equation*}
Therefore using \eqref{eq:J-pointwise} and the Schauder estimate we derive that $J-J_0\in C^{1,\epsilon}_{1-m-\epsilon}$, and in particular $\nabla_{\mathrm{Euc}}J\in C^{0,\epsilon}_{-m-\epsilon}$.\par 
\underline{\emph{Step 4: conclusion using product rule of H\"older norms.}} The components of $\omega$ are $\omega_{ij}=J^k_{\,i}\,g_{kj}$. By step~3 and equation \eqref{eq:metric-hoelder} we notice that their first derivatives lie in $C^{0,\epsilon}_{-m-\epsilon}$. Hence $d\omega\in C^{0,\epsilon}_{-m-\epsilon}$. Hence we have:
\begin{equation}\label{eq:theta-hoelder}
  \theta=\Lambda(d\omega)\in C^{0,\epsilon}_{-m-\epsilon}
\end{equation}
For the functions $x^j$, recall from \cite[lemma~1.3]{HeinLebrun} that the old and new radii are comparable. Therefore we have $x^j=O(r)$. In the ALE chart at infinity, the equation $\Delta_gx^j=-\langle\theta,dx^j\rangle_g$ reads
\begin{equation*}
  \partial_i\bigl(\sqrt{\det g}\,g^{ik}\partial_kx^j\bigr)-\sqrt{\det g}\,g^{ik}\theta_i\,\partial_kx^j=0 
\end{equation*}
This is again in the form of equation \eqref{eq:schauder} with $\beta=1$ and $F=G=0$, since $\theta=O(r^{-1})$. So $x^j\in C^{1,\epsilon}_1$, i.e., $dx^j\in C^{0,\epsilon}_0$. Thereafter, we have $\langle\theta,dx^j\rangle_g\in C^{0,\epsilon}_{-m-\epsilon}$ since $C^{0,\epsilon}_\beta\cdot C^{0,\epsilon}_\gamma\subset C^{0,\epsilon}_{\beta+\gamma}$; which finishes the proof of the lemma.
\end{proof}
\begin{lemma}\label{lem:iota}
	Let $M$ be a complex manifold of dimension $m\geq2$ whose end $M_\infty$ is biholomorphic to $(\mathbb{C}^m\setminus \bar B)/\Gamma$, where $\bar B$ is a closed ball around the origin and $\Gamma\subset U(m)$ a finite group acting freely on the complement of the closed ball. Then the inclusion map $\iota\colon H^{1,1}_{BC,c}(M)\to H^{1,1}_{BC}(M)$ is injective and its image contains $c^{BC}_1(M,J)$. Moreover if $m\geq 3$, then $\iota$ is indeed an isomorphism. 
\end{lemma}
\begin{proof}
	We follow the proof of lemma~1.7 in \cite{HeinLebrun}, where Hein and LeBrun show that the natural inclusion map $H^2_c(M)\to H^2(M)$ in de Rham cohomology is an isomorphism. The proof goes in the following way: this map is part of a long exact sequence, and its two neighbours in this sequence are $H^1$ and $H^2$ of the end of $M$, which both vanish. To carry this argument over to our case, we first need to understand which exact sequence plays this role in Bott--Chern cohomology. Then we would need to study its two outer terms, which again will depend only on the end of $M$, as we will see.\par 
	The first job is to extract the \text{right} exact sequence. For this, we compare three kinds of real forms: forms with compact support, global forms and germs of forms at infinity. A \emph{germ at infinity} is an equivalence class of forms which are defined outside some compact subset of $M$. Two such forms are equivalent iff they agree outside a larger compact subset. This is the usual notion of a germ at a point, applied to the point $\infty$ of the standard one-point compactification $M\cup\{\infty\}$. So a germ only records how a form behaves near infinity. We write $\Omega^{1,1}(M_\infty)$ for the space of germs of $(1,1)$-forms at infinity. Similar notations will be used for functions and three-forms. Let $\mathfrak r$ be the restriction map, which sends a global form to its germ at infinity. We get a commutative diagram:
	\[
\begin{tikzcd}[column sep=2.1em,row sep=1.6em]
	& \text{\small\itshape Compact support}
	& \text{\small\itshape Global forms}
	& \text{\small\itshape Germs at infinity} & \\[-1.1em]
	0 \arrow[r]
	& C^\infty_c(M) \arrow[r,hook,"\iota"] \arrow[d,"dd^c"']
	& C^\infty(M) \arrow[r,"\mathfrak r"] \arrow[d,"dd^c"']
	& C^\infty(M_\infty) \arrow[r] \arrow[d,"dd^c"'] & 0 \\
	0 \arrow[r]
	& \Omega^{1,1}_c(M) \arrow[r,hook,"\iota"] \arrow[d,"d"']
	& \Omega^{1,1}(M) \arrow[r,"\mathfrak r"] \arrow[d,"d"']
	& \Omega^{1,1}(M_\infty) \arrow[r] \arrow[d,"d"'] & 0 \\
	0 \arrow[r]
	& \Omega^3_c(M) \arrow[r,hook,"\iota"]
	& \Omega^3(M) \arrow[r,"\mathfrak r"]
	& \Omega^3(M_\infty) \arrow[r] & 0 
\end{tikzcd}
\]
Each row is exact, because the germ of a global form is zero precisely when the
form has compact support and so the kernel of $r$ consists of the compactly
supported forms. Moreover, $\mathfrak r$ is surjective: given a germ, we multiply a
representative by a cutoff $\chi$ supported in its domain and equal to $1$ near
infinity and then extend it by zero to $M$. As inclusion and restriction commute
with the differentials, thereafter the three columns form a short exact sequence of
complexes.\par 
The cohomology groups of the columns are exactly what we are interested in. In degree
zero, the middle column has cohomology $\mathcal P(M)=\ker dd^c$. These are the
pluriharmonic functions and locally they can be written as the real part
of a holomorphic function. In degree one it has cohomology
$H^{1,1}_{BC}(M)=\ker d/\operatorname{im}dd^c$. In the same way, the left column
gives $H^{1,1}_{BC,c}(M)$ in degree one, and the right column gives the
corresponding cohomology groups $\mathcal P(M_\infty)$ and $H^{1,1}_{BC}(M_\infty)$ of germs
at infinity. Using a standard technique in homological algebra, we can extract a long exact sequence in cohomology using this short exact sequence of complexes. In our case this sequence contains
\[
\begin{tikzcd}[column sep=1.65em]
	\mathcal P(M) \arrow[r,"\mathfrak r_0"]
	& \mathcal P(M_\infty) \arrow[r,"\delta"]
	& H^{1,1}_{BC,c}(M) \arrow[r,"\iota"]
	& H^{1,1}_{BC}(M) \arrow[r,"\mathfrak r_1"]
	& H^{1,1}_{BC}(M_\infty)
\end{tikzcd}
\]
Here $\mathfrak r_0$ and $\mathfrak r_1$ are induced by $\mathfrak r$, and $\delta$ is the connecting homomorphism. We do not need an explicit formula for $\delta$, because we only
use the fact that the sequence is exact. This is exactly the sequence we were looking for. For the de Rham complex, the analogous construction gives the sequence what Hein and LeBrun used in their proof of lemma~1.7 in \cite{HeinLebrun}. The cohomology of the germs is the usual cohomology at infinity of $M$.\par 
	We start by proving the injectivity of $\iota$. By exactness, we have $\ker\iota=\operatorname{im}\delta$. In contrast to the de Rham
	case, the term $\mathcal P(M_\infty)$ is not zero, since it contains the
	constants. However if we can  show that $r_0$ is surjective, that would imply
	$\delta=0$ and thereafter $\iota$ would be injective. Let $f$ be a pluriharmonic function near infinity: $dd^cf=0$. We extend it to
	a pluriharmonic function on whole of $M$ in four steps, see figure~\ref{fig:cut-and-fill}.
	
	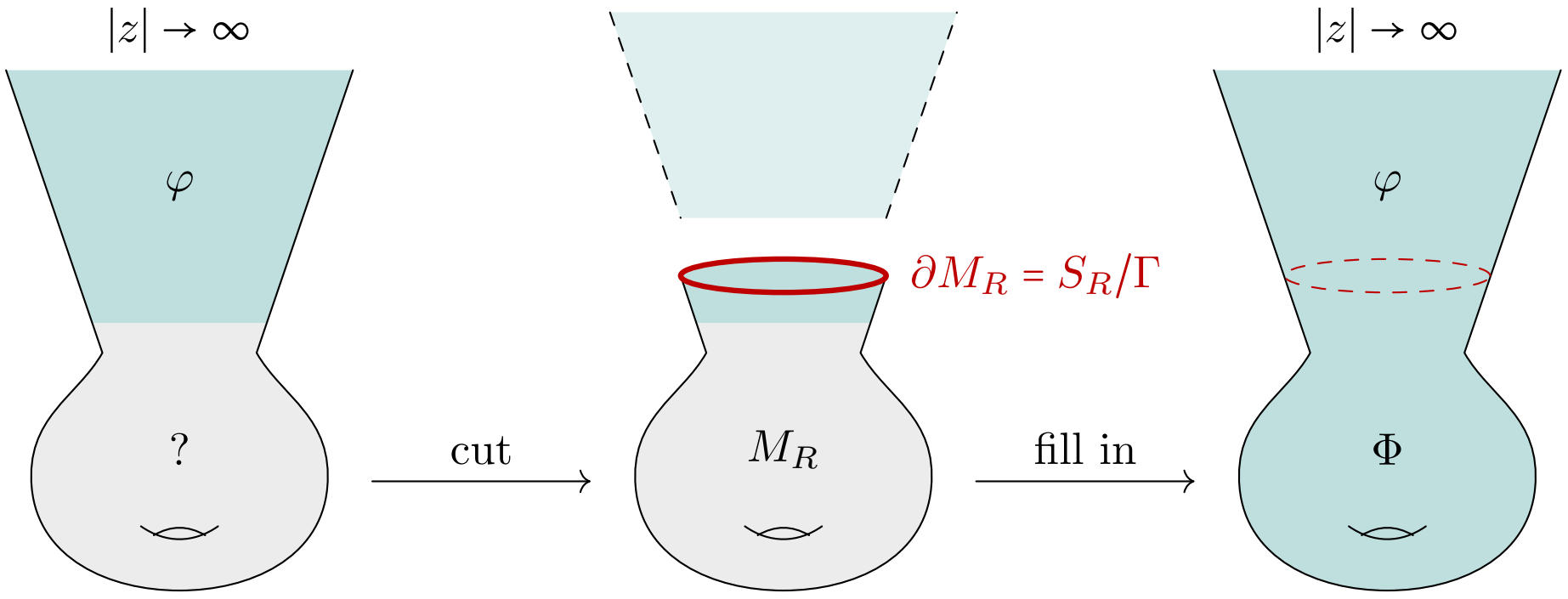
\begin{figure}[ht]
		\centering
		\begin{tikzpicture}[font=\small,line cap=round,line join=round]
			\def\core{.. controls (-.8,-.35) and (-1.2,-.5) .. (-1.15,-1.05)
				.. controls (-1.1,-1.6) and (-.55,-1.85) .. (0,-1.85)
				.. controls (.55,-1.85) and (1.1,-1.6) .. (1.15,-1.05)
				.. controls (1.2,-.5) and (.8,-.35) .. (.6,0)}
			\def\hole{(-.3,-1.35) to[bend right=35] (.3,-1.35)
				(-.2,-1.42) to[bend left=30] (.2,-1.42)}
			\colorlet{known}{teal!25}
			\colorlet{unknown}{gray!15}
			\colorlet{cut}{red!75!black}
			\begin{scope}
				\fill[known] (-.68,.23) -- (-1.35,2.2) -- (1.35,2.2) -- (.68,.23);
				\fill[unknown] (-.68,.23) -- (-.6,0) \core -- (.68,.23);
				\draw (-1.35,2.2) -- (-.6,0) \core -- (1.35,2.2);
				\draw \hole;
				\node at (0,1.3) {$\varphi$};
				\node at (0,-.75) {?};
				\node[above] at (0,2.2) {$|z|\to\infty$};
				\node[below] at (0,-2) {(a) $\varphi$ is known on the end};
			\end{scope}
			\draw[->] (1.5,-1) -- node[above] {cut} (3.2,-1);
			\begin{scope}[xshift=4.7cm]
				\fill[known!50] (-.8,1.05) -- (-1.35,2.65) -- (1.35,2.65) -- (.8,1.05);
				\draw[dashed] (-1.35,2.65) -- (-.8,1.05) (.8,1.05) -- (1.35,2.65);
				\fill[known] (-.68,.23) -- (-.8,.6) -- (.8,.6) -- (.68,.23);
				\fill[unknown] (-.68,.23) -- (-.6,0) \core -- (.68,.23);
				\draw (-.8,.6) -- (-.6,0) \core -- (.8,.6);
				\draw \hole;
				\draw[cut,very thick,fill=known] (0,.6) ellipse [x radius=.8,y radius=.13];
				\node[right,text=cut] at (.85,.6) {$\partial M_R=S_R/\Gamma$};
				\node at (0,-.75) {$M_R$};
				\node[below] at (0,-2) {(b) $M_R$ has a boundary};
			\end{scope}
			\draw[->] (6.2,-1) -- node[above] {fill in} (7.9,-1);
			\begin{scope}[xshift=9.4cm]
				\fill[known] (-1.35,2.2) -- (-.6,0) \core -- (1.35,2.2);
				\draw (-1.35,2.2) -- (-.6,0) \core -- (1.35,2.2);
				\draw \hole;
				\draw[cut,dashed] (0,.6) ellipse [x radius=.8,y radius=.13];
				\node at (0,1.3) {$\varphi$};
				\node at (0,-.75) {$\Phi$};
				\node[above] at (0,2.2) {$|z|\to\infty$};
				\node[below] at (0,-2) {(c) $\Phi$ and $\varphi$ fit together};
			\end{scope}
		\end{tikzpicture}
		\caption{How to extend $\varphi$ from the end to all of $M$. The manifold $M$ has
			no boundary. The sphere $S_R/\Gamma$ is only the boundary of the compact piece
			$M_R$ which we cut off.}
		\label{fig:cut-and-fill}
	\end{figure}
	\emph{Step 1: $f$ is the real part of a holomorphic function.}
	Since $dd^cf=0$, the one-form $d^cf$ is closed near infinity. The end retracts
	onto $S^{2m-1}/\Gamma$, whose first and second real cohomology groups are both zero. Therefore, there exists a real function $g$ near infinity such that
	$d^cf=dg$. The $(0,1)$-part of this equation is $\bar\partial g=i\bar\partial f$.
	Hence $\varphi:=f+ig$ satisfies
	$\bar\partial\varphi=\bar\partial f+i\bar\partial g=0$, so $\varphi$ is
	holomorphic near infinity and $f=\operatorname{Re}\varphi$.\par 
	\emph{Step 2: we truncate $M$ at a large radius.}
	Choose $R$ large enough so that $\varphi$ is defined near $S_R/\Gamma$, where
	$S_R=\{|z|=R\}$. Let $M_R$ be the compact manifold with boundary which we get by
	truncating $M$ at radius $R$. Thus $\partial M_R=S_R/\Gamma$. This boundary is connected and strictly pseudoconvex, because near its boundary $M_R$ is given by $|z|^2\leq R^2$, and $i\partial\bar\partial|z|^2$ is positive.\par 
	\emph{Step 3: we extend $\varphi$ to $M_R$.}
	Since $\varphi$ is holomorphic near the boundary, the restriction of $\varphi$ to $\partial M_R$ is a CR function. This means that it satisfies the Cauchy--Riemann equations in the complex directions tangent to $\partial M_R$. Now by the theorem of Kohn and Rossi \cite{Rossi}, there exists a function $\Phi$ on $M_R$ which is
	holomorphic in the interior and equal to $\varphi$ on $\partial M_R$.\par  
	\emph{Step 4: The gluing argument.}
	Inside $M_R$ and near $\partial M_R$ both $\varphi$ and $\Phi$ are holomorphic,
	and they agree on $\partial M_R$. Since they are both holomorphic, they must agree near
	$\partial M_R$ and therefore $\varphi$ and $\Phi$ fit together to a holomorphic function on all of $M$. Its real part is pluriharmonic on whole of $M$ and equal to $f$ near infinity.\par
	Next we show that the image of $\iota$ contains $c^{BC}_1(M,J)$. Again by exactness, we get $\operatorname{im}\iota=\ker \mathfrak r_1$. Thus a class has a compactly
	supported representative precisely when it vanishes near infinity. Indeed, if
	$\alpha=dd^cu$, then $\alpha-dd^c(\chi u)$ is such a representative. We
	apply this to $c^{BC}_1(M,J)$. This class is represented by the first Chern form of any Hermitian metric on the anti-canonical line bundle $K_M^{-1}$, since any other metric changes this form only by $dd^c$ of a function. At infinity we can compare with the metric which is induced by the Euclidean metric on $\mathbb C^m$. Notice that it is well defined on the end, because $\Gamma\subset U(m)$ preserves the Euclidean metric. Moreover it is flat, because with respect to this metric the holomorphic section $\partial_{z_1}\wedge\dots\wedge\partial_{z_m}$ has constant norm. Hence at
	infinity the first Chern form of any metric on $K_M^{-1}$ is $dd^c$ of a function.
	Hence $\mathfrak r_1(c^{BC}_1(M,J))=0$, and $c^{BC}_1(M,J)$ lies in the image of $\iota$.\par 
	The only thing left to prove is that $\iota$ is also surjective for $m\geq3$. For
	this we show that $H^{1,1}_{BC}(M_\infty)$ vanishes if $m\geq3$. Let $\xi$ be a
	closed real $(1,1)$-form at infinity. Since $H^2(M_\infty,\mathbb R)=H^2(S^{2m-1}/\Gamma,\mathbb R)=0$, we have $\xi=d\beta$
	for a real one-form $\beta$. Moreover, because $\xi$ has no $(0,2)$-component,
	$\bar\partial\beta^{0,1}=0$. We want to show that $\beta^{0,1}$ is
	$\bar\partial$-exact near infinity. For this
	we lift it to $X=\mathbb C^m$, where it is again defined near infinity, and apply
	the same exact sequence to the Dolbeault complex on $X$. We obtain
	\[
	\underbrace{H^{0,1}_{\bar\partial}(X)}_{0}
	\longrightarrow H^{0,1}_{\bar\partial}(X_\infty)
	\longrightarrow \underbrace{H^{0,2}_{\bar\partial,c}(X)}_{0}.
	\]
	Thus the lift of $\beta^{0,1}$ to $X_\infty$ is indeed $\bar\partial$-exact.
	Averaging a potential over $\Gamma$ gives $\beta^{0,1}=\bar\partial u$
	on the end of $M$. Since $\beta$ is real, we get
	\[
	\xi=d(\partial\bar u+\bar\partial u)
	=\partial\bar\partial(u-\bar u)
	=dd^c\operatorname{Im}u 
	\]
	Therefore $H^{1,1}_{BC}(M_\infty)=0$ and by exactness $\iota$ is surjective. For $m=2$ the group $H^{0,2}_{\bar\partial,c}(\mathbb C^2)$ is not zero, because by Serre duality it is dual to the space of holomorphic two-forms on $\mathbb C^2$. Hence the same proof does not go through.
\end{proof}
\begin{proposition}\label{proposition 1}
    Let $(M,g,J)$ be an ALE Gauduchon metric with $\tau>\frac{n-2}{2}=m-1, s\in L^1$ and $|d\omega|=O(r^{-\eta})$ with $\eta>m$ as $r\rightarrow\infty$. Then in any asymptotic holomorphic coordinate system as in lemma \ref{lemma 2.4}, the ADM mass is given by 
    \begin{align}\label{prop formula}
        \mathfrak{m}(M,g)=\lim_{r\rightarrow \infty } \frac{1}{2(2m-1)\pi^m}\int_{S_r/\Gamma}d^c\rho\wedge\omega^{m-1} 
    \end{align}
    for any function $\rho$ with $dd^c\rho=iF_{A^{\mathrm{Ch}}}$ on the end $M_\infty$ such that $\rho=O(r^{-(m-1+\delta)})$ with $\delta>0$ as $r\rightarrow\infty$.
\end{proposition}
\begin{proof}
    Taking the Bartnik-Chru\'sciel coordinate invariance of the mass \cite{Bartnik, Chruciel}, we begin by first checking that the assertion is true in a particular asymptotic coordinate system and for a particular choice of $\rho$.\par 
    We set up the calculations in local coordinates near ``infinity". Let $e: U\subset M\rightarrow Q$ be a local section of the frame bundle $Q$ such that $e$ consists of an orthonormal frame $e=(e_1,\dots,e_n)$ of vector fields defined on the open set $U\subset M$ defined by $e_i=\sum_j(g^{-1/2})_{ij}\,\partial_j$. The local connection form $Z^e=e^*(Z):TU\rightarrow \mathfrak{so}(n)$ is given by the formula:
    \begin{align*}
        Z^e=\sum_{k<l}w_{kl}E_{kl}
    \end{align*}
    where the forms $w_{kl}$ denote the forms defining the Levi-Civita connection, $w_{kl}=g(\nabla e_k,e_l)$ and $E_{kl}$ are the standard basis matrices of the Lie algebra $\mathfrak{so}(n).$ Analogously, we fix a section $s:U\rightarrow P_1$ of the $U(1)$-principal bundle associated to the canonical spin$^\mathbb{C}$-structure and obtain a local connection form 
    \begin{align*}
        A_s=s^*(A):TU\rightarrow i\mathbb{R}
    \end{align*}
    $A_s$ is an imaginary valued one form defined on the set $U.$ A section $\varphi\in\Gamma(U,S)$ of the spinor bundle $S$ over $U$ can be described by a function $\varphi:U\rightarrow\mathbb{C}^{\big(2^{\frac{n}{2}}\big)}$ using a trivialisation of $S$ over $U$ and using the connection $A$ on the corresponding $U(1)$-bundle, we lift the Levi--Civita connection on $S.$ Finally the covariant derivative of $\varphi$ is computed according to the formula \cite{Friedrich}:
    \begin{align}\label{covariant deribative of a spinor}
        \nabla_A\varphi=d\varphi+\frac{1}{2}\sum_{k<l}w_{kl}\,\mathrm{cl}(e_k)\mathrm{cl}(e_l)\varphi+\frac{1}{2}A_s\varphi
    \end{align}
    Now we take $\varphi=\psi_0,A=A_0$ and a bounded subset $N\subset M$ with $\partial N=S_r/\Gamma$, lemmas \ref{Diracimp}, \ref{norm1} and \ref{lemma 1} together give us
    \begin{align}\label{eqn important}
        \int_{S_r/\Gamma} \sum_{i=1}^n \langle\psi_0,L_i\psi_0\rangle *e^i=0
    \end{align}
    Using \eqref{covariant deribative of a spinor} we compute the integrand. First we take care of the part which involves the connection $A_0$.
    \begin{align*}
        &\sum_{i,j=1}^n \big\langle \psi_0,\big(\delta_{ij}+\mathrm{cl}(e_i)\mathrm{cl}(e_j)\big)(A_0)_s(e_j)\psi_0\big\rangle* e^i\\
        &=\sum_{i,j=1}^n \big\langle \psi_0,\mathrm{cl}(e_i)\mathrm{cl}(e_j)(A_0)_s(e_j)\psi_0\big\rangle* e^i+\sum_{i=1}^n\big\langle\psi_0,(A_0)_s(e_i)\psi_0\big\rangle* e^i\\ 
        &=\sum_{i=1}^n\big\langle\psi_0,\mathrm{cl}(e_i)\mathrm{cl}((A_0)_s)\psi_0\big\rangle *e^i +\sum_{i=1}^n\big\langle\psi_0,(A_0)_s(e_i)\psi_0\big\rangle* e^i
    \end{align*}
We use explicit formula \eqref{formula one form} for Clifford action of a one form again to simplify it further. 
\begin{align*}
    &\big\langle\psi_0,\mathrm{cl}(e_i)\mathrm{cl}((A_0)_s)\psi_0\big\rangle +\big\langle\psi_0,(A_0)_s(e_i)\psi_0\big\rangle \\
    &=\big\langle\psi_0,\mathrm{cl}(e_i) \big(\sqrt{2}\,\psi_0 ((A_0)_s)^{0,1} \big)+(A_0)_s(e_i)\psi_0\big\rangle\\ 
    &=\big\langle \psi_0,-2\psi_0\,e_i^{0,1}\righthalfcup((A_0)_s)^{0,1}+(A_0)_s(e_i)\psi_0\big\rangle\\
    &=-2\big\langle\psi_0,\psi_0 ((A_0)_s)^{0,1}(e_i^{0,1})\big\rangle+(A_0)_s(e_i)\\
    &=-2\big\langle\psi_0, \Big(\frac{1}{2}((A_0)_s+i (A_0)_s\circ J)\Big)\Big(\frac{1}{2}(e_i+i Je_i)\Big)\psi_0\big\rangle+(A_0)_s(e_i)\\ 
    &=\big\langle\psi_0,\big(-(A_0)_s(e_i)-i(A_0)_s(Je_i)+(A_0)_s(e_i)\big)\psi_0\big\rangle\\
    &=-i(A_0)_s(Je_i)
\end{align*}
One can in fact choose an orthonormal basis at $p\in M$ of the form $\{e_i\}=\{e_k,Je_k\}$ such that $\omega=\sum_k e^k\wedge Je^k$. We get 
\begin{align*}
    \sum_{i=1}^n i(A_0)_s(Je_i)*e^i &=\sum_{i=1}^n iA_s^{\mathrm{Ch}}(Je_i)*e^i-\frac{1}{2}\sum_{i=1}^n(J\theta)_s(Je_i)*e^i \\
    &=iA_s^{\mathrm{Ch}}\wedge\frac{\omega^{m-1}}{(m-1)!}-\frac{1}{2}\sum_{i=1}^n\theta_s(e_i)*e^i\\
    &=iA_s^{\mathrm{Ch}}\wedge\frac{\omega^{m-1}}{(m-1)!}-\frac{1}{2}*\theta_s
\end{align*}
Notice that this calculation is purely linear and does not see if $\omega$ is closed or not.\par 
Thus, the total integrand breaks down into three parts. The point is that the part which sees the Levi--Civita connection sees the ADM mass, so all we have to do is to identify the rest. We get
    \begin{align}
        \lim_{r\rightarrow\infty}\int_{S_r/\Gamma} \sum_{i=1}^n \langle\psi_0,L_i\psi_0\rangle *e^i=0
    \end{align}
    Since 
    \begin{align*}
        L_i=\sum_{j=1}^n\big(\delta_{ij}+\mathrm{cl}(e_i)  \mathrm{cl}(e_j)\big)\nabla_j
    \end{align*}
where \begin{align*}
        \nabla_j\psi_0&=\frac{1}{2}\sum_{k<l}w_{kl}\,\mathrm{cl}(e_k)\mathrm{cl}(e_l)\psi_0+\frac{1}{2}(A_0)_s\psi_0\\
        &=\frac{1}{4}\sum_{k\neq l}w_{kl}\,\mathrm{cl}(e_k)\mathrm{cl}(e_l)\psi_0+\frac{1}{2}A_s^{\mathrm{Ch}}\psi_0+\frac{i}{4}(J\theta)_s\psi_0
    \end{align*}
the integration breaks into three parts, the first part is related to the Levi--Civita connection and hence identifies the mass $\mathfrak{m}(M,g)$ by the work of Bartnik \cite{Bartnik}.
\begin{align*}
    &\lim_{r\rightarrow\infty}\int_{S_r/\Gamma}\frac{1}{4}\sum_{k\neq l}\sum_{i,j=1}^n\big\langle\psi_0,\big(\delta_{ij}+\mathrm{cl}(e_i)\mathrm{cl}(e_j)\big)w_{kl}(e_j)\mathrm{cl}(e_k)\mathrm{cl}(e_l)\psi_0\big\rangle* e^i\\
    &=\frac{1}{4}\lim_{r\rightarrow\infty}\int_{S_r/\Gamma} \sum\big(\partial_i(\phi^*g)_{ij}(x)-\partial_j(\phi^*g)_{ii}(x)\big)\partial_j \righthalfcup dx\\
    &=\frac{(2m-1)\pi^m}{(m-1)!}\mathfrak{m}(M,g)
\end{align*}
The second part gives
\begin{align*}
    -\frac{1}{2}\lim_{r\rightarrow\infty}\int_{S_r/\Gamma}iA_s^{\mathrm{Ch}}\wedge\frac{\omega^{m-1}}{(m-1)!}=-\frac{1}{2(m-1)!}\lim_{r\rightarrow\infty}\int_{S_r/\Gamma}d^c\rho_1\wedge\omega^{m-1}
\end{align*}
where $\rho_1=-\frac{1}{2}\log\det(2g_{j\bar k})$ is the canonical potential in the asymptotic holomorphic coordinates. We need to give a justification why $\rho_1$ is well defined at infinity. Notice that arguing as in the first paragraph of the proof of lemma 1.4 in Hein--LeBrun \cite{HeinLebrun}, we may choose the asymptotic holomorphic coordinates so that the action of \(\Gamma\) is linear and unitary. Therefore for any $\gamma\in\Gamma\subset U(m)$, we get
\begin{align*}
    \det(g_{j\bar k})(\gamma z)=|\det\gamma|^{-2}\det(g_{j\bar k})(z)
\end{align*}
Thus $\rho_1$ descends to the quotient. Using the ALE estimates we have $\rho_1=O(r^{1-m-\delta})$ for some $\delta>0$. We need to justify two things. Firstly, the limit in equation \eqref{prop formula} is well defined, i.e., it does not depend on the choice of $\rho$. To show this we prove that near infinity there is only one such function $\rho$. Let $\rho_2$ be another function on the end with $dd^c\rho_2=iF_{A^{\mathrm{Ch}}}$ and $\rho_2=O(r^{1-m-\delta})$ for some $\delta>0$. Take $u=\rho_1-\rho_2$. Then we have $dd^cu=0$ and $u\to0$ at infinity. We lift $u$ to the universal cover of the end. After enlarging the compact set $K$ if necessary, the universal cover is $\{z\in\mathbb{C}^m:|z|>R\}$ for some $R>0$. Following the same argument in step 1 in the proof of lemma~\ref{lem:iota}, we get that $u$ is the real part of a holomorphic function $\varphi$ there. Now by Hartogs' theorem, $\varphi$ extends to an entire function on $\mathbb{C}^m$. Its real part is bounded, because it is continuous and tends to zero at infinity. So the entire function $e^{\varphi}$ is bounded and therefore by Liouville's theorem it is constant. Hence $u$ is constant and since $u\to0$ we get $u\equiv0$, i.e., $\rho_2=\rho_1$ near infinity.\par 
Secondly, we need to show that in the right hand side of the mass formula \eqref{prop formula}, the limit actually converges. Notice that for any smooth function $u$ and any form $\Omega\in\Omega^{m-1,m-1}$ we have
\begin{equation*}
  d^cu\wedge d\Omega=-du\wedge d^c\Omega\qquad[d^c=i(\bar\partial-\partial)\text{ is used}]
\end{equation*}
Thereafter we get:
\begin{align}
  d(d^cu\wedge\Omega-u\,d^c\Omega)&=dd^cu\wedge\Omega-d^cu\wedge d\Omega-du\wedge d^c\Omega-u\,dd^c\Omega\notag\\
  &=dd^cu\wedge\Omega+du\wedge d^c\Omega-du\wedge d^c\Omega-u\,dd^c\Omega\notag\\
  &=dd^cu\wedge\Omega-u\,dd^c\Omega\label{eqn1}
\end{align} 
Now let $r_2>r_1$ and denote by $A_{r_1,r_2}$ the annulus bounded by $S_{r_1}/\Gamma$ and $S_{r_2}/\Gamma.$ We get
\begin{align*}
    &\Big|\int_{S_{r_2}/\Gamma}d^c\rho\wedge \omega^{m-1}-\int_{S_{r_1}/\Gamma} d^c\rho\wedge\omega^{m-1}\Big|\\
    &=\Big|\int_{A_{r_1,r_2}}d(d^c\rho\wedge\omega^{m-1})\Big|\\
    &=\Big|\int_{A_{r_1,r_2}} (iF_{A^{\mathrm{Ch}}}\wedge \omega^{m-1}-d^c\rho\wedge d\omega^{m-1})\Big|\\
    &=\Big|\int_{A_{r_1,r_2}} (m-1)!\, i\Lambda F_{A^{\mathrm{Ch}}} \,d\mathrm{v}_g+\int_{A_{r_1,r_2}} d\rho\wedge d^c\omega^{m-1}\Big|\\
    &=\Big|\frac{(m-1)!}{2}\int_{A_{r_1,r_2}}\big(s+\frac{1}{2}|d\omega|^2\big)\,d\mathrm{v}_g+\int_{A_{r_1,r_2}} d(\rho\wedge d^c\omega^{m-1})\Big|\\
    &=\Big|\frac{(m-1)!}{2}\int_{A_{r_1,r_2}}\big(s+\frac{1}{2}|d\omega|^2\big)\,d\mathrm{v}_g+\int_{S_{r_2}/\Gamma}\rho\wedge d^c\omega^{m-1}-\int_{S_{r_1}/\Gamma}\rho\wedge d^c\omega^{m-1}\Big|\\
    &\longrightarrow 0\,\,\text{as }r_1, r_2\longrightarrow\infty
\end{align*}
since by hypothesis, $\big(s+\frac{1}{2}|d\omega|^2\big)\in L^1$ and 
\begin{align*}
    |\rho\wedge d^c\omega^{m-1}|=O(r^{-(\eta+m+\delta-1)})\,\,\,\text{as }r\rightarrow\infty\,\,\,\text{and }(\eta+m+\delta-1)>2m-1
\end{align*}
Finally the third part contributes to zero since
\begin{align*}
    \int_{S_r/\Gamma}*\theta=\int_{M_r}d*\theta=0
\end{align*}
by the Gauduchon condition, where $M_r$ is the compact manifold with boundary obtained by truncating $M$ at radius $r$, so that $\partial M_r=S_r/\Gamma$. The proposition follows by combining all three parts.
\end{proof}
\begin{proof}[Proof of theorem \ref{Gauduchon}]
As in the previous proposition, choose a function $\rho$ with appropriate decay conditions at $M_\infty$ such that in the asymptotic holomorphic coordinates, we have $dd^c\rho=iF_{A^{\mathrm{Ch}}}$. Next, choose a cut-off function $f:M\rightarrow [0,1]$ which vanishes on a neighbourhood of the compact region $M\setminus M_\infty$ and satisfies $f\equiv 1$ for $r\geq R_0$, where $R_0$ is a sufficiently large real number. Define
\begin{align*}
    \xi=iF_{A^{\mathrm{Ch}}}-dd^c(f\rho)
\end{align*}
Hence $\frac{\xi}{2\pi}$ represents the class $\iota^{-1}c_1^{BC}(M,J)$ in the compactly supported cohomology $H^{1,1}_{BC,c}$. For $\tilde R > R_0$, let $M_{\tilde R}$ be the compact manifold with boundary obtained by truncating $M$ at radius $\tilde R$, so that $\partial M_{\tilde R} = S_{\tilde R}/\Gamma$. Since the metric is Gauduchon we have \cite{Gad}
\begin{align*}
iF_{A^{\mathrm{Ch}}} \wedge \omega^{m-1}
= \frac{2s+|d\omega|^2}{4m}\,\omega^m
= \frac{(m-1)!}{4}(2s+|d\omega|^2)\, d\mathrm{v}_g
\end{align*}
Thus we obtain
\begin{align*}
\frac{(m-1)!}{4}\int_{M_{\tilde R}} (2s+|d\omega|^2)\, d\mathrm{v}_g
= \int_{M_{\tilde R}} iF_{A^{\mathrm{Ch}}}\wedge \omega^{m-1}
= \int_{M_{\tilde R}} \big(\xi + dd^c(f\rho)\big)\wedge \omega^{m-1}
\end{align*}
It follows that
\begin{align*}
&2\pi \,\langle \iota^{-1}(c_1^{BC}),[\omega^{m-1}]_A\rangle\\
&= \int_M \xi \wedge \omega^{m-1} \\
&= \int_{M_{\tilde R}} \xi \wedge \omega^{m-1} \\
&= - \int_{M_{\tilde R}} dd^c(f\rho) \wedge \omega^{m-1}
   + \frac{(m-1)!}{4}\int_{M_{\tilde R}} (2s+|d\omega|^2)\, d\mathrm{v}_g
\end{align*}
Using equation \eqref{eqn1} we get
\begin{align*}
    dd^c(f\rho) \wedge \omega^{m-1}=d(d^c(f\rho)\wedge\omega^{m-1}-f\rho d^c\omega^{m-1})
\end{align*}
Thereafter the equation reads
\begin{align}
&2\pi \,\langle \iota^{-1}(c_1^{BC}),[\omega^{m-1}]_A\rangle\nonumber\\
&= - \int_{\partial M_{\tilde R}} d^c(f\rho) \wedge \omega^{m-1}+\int_{\partial M_{\tilde R}}f\rho d^c\omega^{m-1}
   + \frac{(m-1)!}{4}\int_{M_{\tilde R}} (2s+|d\omega|^2)\, d\mathrm{v}_g\nonumber \\
&= - \int_{S_{\tilde R}/\Gamma} d^c\rho \wedge \omega^{m-1}
   + \frac{(m-1)!}{4}\int_{M_{\tilde R}} (2s+|d\omega|^2)\, d\mathrm{v}_g +\int_{S_{\tilde R}/\Gamma}\rho d^c\omega^{m-1}\label{eq useful}
\end{align}
We have 
\begin{align*}
    \lim_{\tilde R\rightarrow\infty}\int_{S_{\tilde R}/\Gamma}\rho d^c\omega^{m-1}=0
\end{align*}
since
\begin{align*}
    |\rho\wedge d^c\omega^{m-1}|=O(r^{-(\eta+m+\delta-1)})\,\,\,\text{as }r\rightarrow\infty\,\,\,\text{and }(\eta+m+\delta-1)>2m-1
\end{align*}
Finally taking the limit as $\tilde R \to \infty$, rearranging terms and invoking the mass
formula from proposition \ref{proposition 1}, we obtain
\begin{align*}
\mathfrak{m}(M,g)
=
-\frac{\langle \iota^{-1}c_1^{BC}(M,J),[\omega^{m-1}]_A\rangle}{(2m-1)\pi^{m-1}}
+\frac{(m-1)!}{8(2m-1)\pi^m}
\int_M (2s+|d\omega|^2)\, d\mathrm{v}_g
\end{align*}
which completes the proof.
\end{proof}
\section{Positive mass theorem and Penrose inequality for AE Gauduchon metrics}\label{3}
\begin{proof}[Proof of theorem \ref{Penrose Gauduchon}]
We again mimic the approach taken in Hein--LeBrun \cite{HeinLebrun}. First notice that using our lemma \ref{lemma 2.4} (this replaces lemmas 1.1, 1.2, 1.3 in \cite{HeinLebrun}) and lemma 1.4 in \cite{HeinLebrun}, we can compactify $(M,J)$ as a complex manifold $(X,J_X)$ by adding a copy of $\mathbb{CP}^{m-1}$ at the end. The proof is exactly same as the first part of the proof of lemma 1.4 in \cite{HeinLebrun}. In Hein and LeBrun's case, the AE manifold is K\"ahler and the compactification is also K\"ahler. We have a slightly weaker condition: the metric is Gauduchon, hence we cannot expect the compactification to be K\"ahler, however the argument of lemma~2.10 in \cite{ALEKahler} tells us that it is Moishezon. Consequently, arguing as in proposition~2.11 in \cite{ALEKahler} we get: $H^1(X,\mathcal O)=0$. Now following the same reasoning as proposition 1.12 in \cite{HeinLebrun} we obtain: $(M,J)$ admits a proper holomorphic degree one map $F: M\rightarrow\mathbb{C}^m$, which is biholomorphic outside a compact set. We now consider the holomorphic $m$-form
\begin{align*}
    \Upsilon: F^* (dz_1\wedge\cdots\wedge dz_m)
\end{align*}
which is a holomorphic section of the canonical line bundle of $M$. The zero set of $\Upsilon$ is locally the zero set of a non-trivial holomorphic function, it is purely of complex codimension one, moreover we know this locus is compact because $F$ is a biholomorphism outside of a compact set. Breaking up the locus $\Upsilon= 0$ as a finite union of its irreducible components $D_j$, and assigning each of these an integer multiplicity $n_j$ given by the order of vanishing of $\Upsilon$ along $D_j$, we
can thus express the divisor $D$ as
\begin{align*}
    D=\sum_j n_j\,D_j 
\end{align*}
Next equip the canonical bundle \(K_M\) with the Hermitian metric induced by \(g\), we call this Hermitian metric $g$ again with abuse of notation. We have an equality as currents:
\begin{align*}
    dd^c \log|\Upsilon|_g=2\pi\sum_j n_j\,D_j+iF_{A^{\mathrm{Ch}}}\qquad{[\text{equation (3.11) in  \cite{Demailly}}}]
\end{align*}
This equation is also known as the Poincar\'e--Lelong formula in the literature (e.g., see theorem  2.3.3 in \cite{Ma}). Now set $\rho:=\log|\Upsilon|_g$. At infinity $\Upsilon$ has no zeros and $dd^c\rho=iF_{A^{\mathrm{Ch}}}$. Take a cut-off function $f$ as in the proof of theorem~\ref{Gauduchon} which also vanishes near $\bigcup_jD_j$. Then $\xi:=iF_{A^{\mathrm{Ch}}}-dd^c(f\rho)$ has compact support, and $\frac{\xi}{2\pi}$ represents $\iota^{-1}c_1^{BC}(M,J)$. Thereafter we get
\begin{align*}
    2\pi\langle \iota^{-1}c_1^{BC},[\omega^{m-1}]_A\rangle &=\int_M\xi\wedge \omega^{m-1}\\
    &=\int_M (iF_{A^{\mathrm{Ch}}}-dd^c(f\rho))\wedge\omega^{m-1}\\
    &=-2\pi\sum_j n_j\int_{D_j}\omega^{m-1}+\int_M dd^c((1-f)\rho)\wedge\omega^{m-1}
\end{align*}
Using equation \eqref{eqn1} we get
\begin{align*}
    \int_M dd^c((1-f)\rho)\wedge\omega^{m-1}&=\lim_{r\rightarrow \infty}\int_{M_r}dd^c((1-f)\rho)\wedge\omega^{m-1}\\
    &=\lim_{r\rightarrow\infty}\int_{S_r} \big(d^c((1-f)\rho)\wedge\omega^{m-1}-(1-f)\rho\wedge d^c\omega^{m-1}\big)\\
    &=0
\end{align*}
Thus, we have 
\begin{align*}
    -\langle \iota^{-1}c_1^{BC}(M,J),[\omega^{m-1}]_A\rangle =[\omega^{m-1}](D)
\end{align*}
and
\begin{align*}
    \frac{4\pi^m(2m-1)}{(m-1)!}\mathfrak{m}(M,g)=\int_M\big(s+\frac{1}{2}|d\omega|^2\big) \,d\mathrm{v}_g+\frac{4\pi}{(m-1)!}\,[\omega^{m-1}](D)
\end{align*}
This proves the Penrose inequality stated in theorem \ref{Penrose Gauduchon}. As mentioned in theorem~5.1 in \cite{HeinLebrun}, $\bigcup_j D_j$ being empty implies $\Upsilon=F^* dz_1\wedge\cdots\wedge dz_m$ is everywhere non-zero and this happens iff $F$ has no critical points, or in other words iff $F$ is a local diffeomorphism. However, $F$ is a degree $1$ proper holomorphic
map. Hence $F$ being a local diffeomorphism implies that it is actually a global biholomorphism. The equality case forces $s\equiv 0,|d\omega|\equiv 0$, i.e., $(M,g,J)$ is scalar flat K\"ahler.
\end{proof}
\begin{proof}[Proof of theorem \ref{PMT Gauduchon}]
    Theorem \ref{Penrose Gauduchon} implies that $\mathfrak{m}(M,g)\geq 0$ for $s\geq 0$. If the mass is zero, $d\omega\equiv 0$ is forced. Hence we descend to the K\"ahler case and the theorem follows from its K\"ahler counterpart theorem~5.2 in \cite{HeinLebrun}. 
\end{proof}
\section{From Hermitian to Gauduchon and back}\label{4}
Throughout this section $(M,g,J)$ is taken to be a Hermitian ALE manifold of complex dimension $\frac{n}{2}=m\ge 3$, of order $\tau>m-1$, with $|d\omega|=O(r^{-\eta})$, $\eta>m$. We fix $\epsilon$ as in lemma~\ref{lemma 2.4} and put
\[
  q=m-1+\epsilon ,\qquad C_m:=\frac{4\pi^m(2m-1)}{(m-1)!}
\]
Therefore we have $\theta\in C^{0,\epsilon}_{-q-1}$ in the original ALE chart, and in asymptotic holomorphic coordinates
$g_{jk}-\delta_{jk}=O(r^{-q})$, $\partial g=O(r^{-q-1})$ and
$|\theta|\le C|d\omega|=O(r^{-q-1})$.
\subsection{The normalised Gauduchon representative}
In this subsection we consider $m\geq 2$. 
\begin{proof}[Proof of theorem~\ref{Gaudmetric}]
We start with two pointwise identities, verified in a unitary coframe
$\{e^k,Je^k\}$: for any real one-form $\lambda$ and any function $\varphi$ we have,
\begin{equation}\label{eq:star}
  J\lambda\wedge\omega^{m-1}=(m-1)!\,{*\lambda},\qquad d^c\varphi=J\,d\varphi .
\end{equation}
Now equation~1.1.5 in \cite{Gauduchon} gives us $d\omega=(d\omega)_p+\frac1{m-1}\theta\wedge\omega$ and primitive
three forms are annihilated by $\omega^{m-2}$. Thus we have
$d(\omega^{m-1})=\theta\wedge\omega^{m-1}$. Applying $J$ on both sides gives us $d^c(\omega^{m-1})=J\theta\wedge\omega^{m-1}=(m-1)!\,{*\theta}$. Hence for a positive function $v$, we get
\begin{equation}\label{eq:ddcv}
  d^c(v\,\omega^{m-1})=(m-1)!\,{*(dv+v\theta)},\qquad
  dd^c(v\,\omega^{m-1})=-(m-1)!\;d^*(dv+v\theta)\,d\mathrm{v}_g 
\end{equation}
For $h:=v^{1/(m-1)}g$ we have $\omega_h^{m-1}=v\,\omega^{m-1}$. Therefore
\begin{equation}\label{eq:gaudeq}
  h=v^{1/(m-1)}g \ \text{is Gauduchon}\iff d^*\big(dv+v\theta\big)=0 
\end{equation}
We follow Gauduchon's work in the compact case \cite{GauduchonMetric, Gad}. Put
\[
 P\varphi:=\Delta_g\varphi+\langle\theta,d\varphi\rangle,\text{  and  }\, Lv:=d^*(dv+v\theta)
\]
Here we use geometer's Laplacian $\Delta_g=d^*d$. For $\varphi\in C^\infty_c(M)$ and $v\in C^2(M),\int_Mv\,P\varphi\,d\mathrm{v}_g=\int_M\langle dv+v\theta,d\varphi\rangle\,d\mathrm{v}_g=\int_M(Lv)\,\varphi\,d\mathrm{v}_g$.
So $L$ is the formal adjoint of $P$, and by \eqref{eq:gaudeq} the metric $h$ is
Gauduchon if and only if $Lv=0$. Therefore, we are looking for a positive solution $v$ of $Lv=0$ with $v\to1$ at infinity.\par 
In the compact case, Gauduchon's argument \cite{GauduchonMetric, Gad} to show the existence of a unique positive solution to the pde has three major steps. First, he shows that since $P$ has no zeroth order term, its kernel consists of the constants by the maximum principle. Secondly, since $P$ has index zero, $\ker L$ is a line. And lastly the final step requires to prove that the line is spanned by a positive function. We follow the same steps, however since we are on a non compact manifold, we will need the weighted theory of the Laplacian on ALE manifolds. In the ALE case, the decay condition at infinity excludes the constants in Kernel of $P$, so $P$ becomes an isomorphism between weighted Sobolev spaces and in the end we obtain the desired solution $v$ by duality.\par
We define the weighted Sobolev spaces needed to carry out the proof. Extend $r$ to a smooth positive function on $M$. For $1<p<\infty$, $k\ge0$ and $\beta\in\mathbb{R}$ let $L^p_{k,\beta}$ be the completion of $C^\infty_c(M)$ in the norm
\begin{equation*}
  \|u\|^p_{L^p_{k,\beta}}=\sum_{j\le k}\int_M\bigl|r^{\,j-\beta}\nabla^ju\bigr|^p\,r^{-n}\,d\mathrm{v}_g 
\end{equation*}
as in \cite{Bartnik}. Here $\beta$ is the rate of growth. The pairing $\int_M fw\,d\mathrm{v}_g$ identifies the dual of $L^p_{0,\beta}$ with $L^{p'}_{0,-n-\beta}$, where $\frac1p+\frac1{p'}=1$. We state four standard facts which will be used throughout in the rest of the proof. 
\begin{itemize}
\item[(F1)] For $\beta\in(2-n,0)$ the Laplacian $\Delta_g\colon L^p_{2,\beta}\to L^p_{0,\beta-2}$ is an isomorphism; follows from \cite[proposition~2.2]{Bartnik}. 
\item[(F2)] For $p>n$, $L^p_{2,\beta}\subset C^{1,\gamma}_\beta$ with
$\gamma=1-n/p$ (weighted Sobolev embedding); follows from \cite[theorem~1.2]{Bartnik}, applied to $u$ and $\nabla u$. 
\item[(F3)] For $\beta<\beta'$ the inclusion $L^p_{1,\beta}\to L^p_{0,\beta'}$
is compact (weighted Rellich lemma); follows from \cite[lemma~1.4]{Bartnik}.
\item[(F4)] Let $X$ be a smooth one form and $u$ be a smooth function on $M$ with $u\to0$ as $r\rightarrow\infty$. If $\Delta_gu+\langle X,du\rangle\ge0$, then $u>0$ or $u\equiv0$. Indeed, if $u$ is not positive, it attains a minimum $\le0$. Then $u$ is constant by the strong maximum principle \cite[theorem~3.5]{GT}, and the constant is zero.
\end{itemize}
The references for (F1)--(F3) in Bartnik's paper \cite{Bartnik} treat asymptotically Euclidean (AE) ends. For ALE ends one applies the same proofs to $\Gamma$-invariant functions on the universal cover of the end. From now on, for the rest of the proof we fix a $p>n$. Now we are ready to spell out the details of the steps of the proof.\par
\underline{\emph{Step 1: $P$ is an isomorphism.}} Let $\beta\in(2-n,0)$. The first order part of $P:\varphi\mapsto\langle\theta,d\varphi\rangle$ is the composition of the following maps.
\begin{equation*}
  L^p_{2,\beta}\xrightarrow{\;d\;}L^p_{1,\beta-1}\hookrightarrow L^p_{0,\beta-1+q}\xrightarrow{\;\langle\theta,\,\cdot\,\rangle\;}L^p_{0,\beta-2}
\end{equation*}
The inclusion is compact by (F3), and the last map is bounded because $|\theta|\le Cr^{-q-1}$. Therefore the first order part of $P$ is compact and hence by (F1) the operator $P\colon L^p_{2,\beta}\to L^p_{0,\beta-2}$ is Fredholm of index zero. If $P\varphi=0$, then $\varphi$ is smooth by standard elliptic regularity and tends to zero at infinity by (F2). Thereafter we can apply (F4) to both $\varphi$ and $-\varphi$. Since $P(\varphi)=P(-\varphi)=0$, if $\varphi\not\equiv0$, we would get $\varphi>0$ and $\varphi<0$ at the same time. Thus $\varphi=0$, i.e., $P$ is injective. Since its index is zero, $P$ is an
isomorphism.\par 
\underline{\emph{Step 2: construction of $v$.}} From now on let $\beta=q+2-n$. Since $q=m-1+\epsilon<2m-2=n-2$, we have $\beta\in(2-n,0)$. Moreover we get
\begin{equation*}
  \bigl(L^p_{0,\beta-2}\bigr)^*=L^{p'}_{0,-q},\qquad \bigl(L^p_{0,\beta-1}\bigr)^*=L^{p'}_{0,-q-1}
\end{equation*}
Our hypothesis tells us $|\theta|\le C|d\omega|=O(r^{-m-\epsilon_2})$ with $m+\epsilon_2>m+\epsilon=q+1$, so $\theta\in L^{p'}_{0,-q-1}$. Hence $\varphi\mapsto-\int_M\langle\theta,d\varphi\rangle\,d\mathrm{v}_g$ is a bounded functional on $L^p_{2,\beta}$. Composed with $P^{-1}$ it becomes a bounded functional on $L^p_{0,\beta-2}$. Therefore by duality there exists a unique $w\in L^{p'}_{0,-q}$ with
\begin{equation}\label{eq:def-w}
  \int_M w\,P\varphi\,d\mathrm{v}_g=-\int_M\langle\theta,d\varphi\rangle\,d\mathrm{v}_g\qquad\text{for all }\varphi\in L^p_{2,\beta}
\end{equation}
For $\varphi\in C^\infty_c(M)$ we have $\int_M\Delta_g\varphi\,d\mathrm{v}_g=0$, so the right hand side is $-\int_MP\varphi\,d\mathrm{v}_g$. Thus $v:=1+w$ satisfies $\int_Mv\,P\varphi\,d\mathrm{v}_g=0$ for all $\varphi\in C^\infty_c(M)$, i.e., $Lv=0$ in the sense of distributions, and again $v$ is smooth by elliptic regularity.\par 
\underline{\emph{Step 3: decay of $w=v-1$.}} In the ALE chart at infinity we have $g_{ij}=\delta_{ij}+a_{ij}$ with $a_{ij}\in C^{1,\alpha}_{-\tau}$ as in definition~\ref{ALE}. Now in this chart at infinity, $Lv=0$ reads
\begin{equation}\label{eq:w-chart}
  \partial_i\Bigl(\sqrt{\det g}\,g^{ij}\bigl(\partial_jw+\theta_jw\bigr)\Bigr)=-\partial_i\Bigl(\sqrt{\det g}\,g^{ij}\theta_j\Bigr)
\end{equation}
The matrix $\sqrt{\det g}\,g^{ij}=\delta_{ij}-a_{ij}+\frac12\bigl(\sum_ka_{kk}\bigr)\delta_{ij}+O(|a|^2)$ is a smooth function of the $a_{ij}$s, therefore it lies in $C^{0,\epsilon}_0$ and tends to $\delta_{ij}$ as $r\rightarrow\infty$. Next we will implement the same scaling idea explained in the proof of lemma \ref{lemma 2.4} to use local bounds at infinity to get global weighted bounds. Fix $x_0$ with $|x_0|=r$ large, let $\varrho=r/5$, and write $u_\varrho(y)=u(x_0+\varrho y)$ for $y\in B_1$. Then $w_\varrho$ solves \eqref{eq:w-chart} with $g$ replaced by $g_\varrho$ and $\theta$ by $\varrho\,\theta_\varrho$. By \eqref{eq:rescaling} and \eqref{eq:metric-hoelder}, the leading coefficients are uniformly elliptic in the sense of \cite{GT} and bounded in $C^{0,\epsilon}(B_1)$. Using \eqref{eq:rescaling} and \eqref{eq:theta-hoelder}, we also get $\|\varrho\,\theta_\varrho\|_{C^{0,\epsilon}(B_1)}\le Cr^{-q}$. The interior estimates \cite[theorems~8.17 and~8.32]{GT} therefore give us
\begin{equation*}
  \|w_\varrho\|_{C^{1,\epsilon}(B_{1/2})}\le C\bigl(\|w_\varrho\|_{L^{p'}(B_1)}+r^{-q}\bigr)\le Cr^{-q}
\end{equation*}
The last inequality holds because $\|w_\varrho\|_{L^{p'}(B_1)}\le Cr^{-q}\,\|w\|_{L^{p'}_{0,-q}}$. Scaling back, we get the desired decay conclusion: $w\in C^{1,\epsilon}_{-q}$.\par 
\underline{\emph{Step 4: $v$ is positive.}} Let $f\in C^\infty_c(M)$ with $f\ge0$ and $f\not\equiv0$, and let $\varphi=P^{-1}f$. By the same reasoning used in step~1, $\varphi$ is smooth and positive, and it tends to zero at infinity. Since $f=P\varphi=\Delta_g\varphi+\langle\theta,d\varphi\rangle$, equation \eqref{eq:def-w} gives us
\begin{align*}
  \int_M fv\,d\mathrm{v}_g
  &=\int_M\bigl(f-\langle\theta,d\varphi\rangle\bigr)\,d\mathrm{v}_g
   =\int_M\Delta_g\varphi\,d\mathrm{v}_g\\
  &=\lim_{t\to0}\int_{\{\varphi>t\}}\Delta_g\varphi\,d\mathrm{v}_g
   =\lim_{t\to0}\int_{\{\varphi=t\}}|d\varphi|\,dA_g\ \ge\ 0 
\end{align*}
Few points need to be justified. Notice that $\langle\theta,d\varphi\rangle$ is integrable by the duality in step~2, and $t>0$ runs through the regular values of $\varphi$, which are dense by Sard's theorem. The sets $\{\varphi>t\}$ are relatively compact and exhaust $M$. The last equality is due to the divergence theorem, we used that the outer unit normal of $\{\varphi>t\}$ is $-\nabla\varphi/|\nabla\varphi|$. As $f$ was arbitrarily chosen, $v\ge0$. Since $v\to1$, it is not identically zero, and Harnack's inequality \cite[theorem~8.20]{GT} gives us $v>0$.\par 
\underline{\emph{Step 5: $v$ is unique.}} Let $\tilde v$ be another smooth solution of $L\tilde v=0$ with $\tilde v\to1$ as $r\rightarrow\infty$, and put $b=\tilde v/v$. We get
\begin{equation*}
  0=d^*\bigl(d(bv)+bv\theta\bigr)=v\,\Delta_gb-\langle 2\,dv+v\theta,db\rangle 
\end{equation*}
We divide by $v$ and apply (F4) to $\pm(b-1)$. This gives us $b\equiv1$. In particular we see that $v$ does not depend on $\epsilon$.
\end{proof}
\subsection{Positive mass theorem and Penrose inequality for AE Hermitian metrics}
Let $h=u^{2/(m-1)}g$ be the normalised Gauduchon representative of $g$ and $v=u^2$, so that $\omega_h^{m-1}=u^2\omega^{m-1}$. The idea is to use the mass formula for the Gauduchon metric $h$ and to rewrite each of its terms through $g$ and the conformal factor $u$. However we cannot directly apply theorem~\ref{Gauduchon} to $h$, because the scalar curvature of $h$ need not be integrable, even though the scalar curvature of $g$ is integrable. So we stay at a finite radius $r$, do the whole computation on the truncated manifold $M_r$, and let $r\to\infty$ only at the very end of this scheme. At a finite radius, the conformal factor $u$ produces two boundary terms, one from the mass of $h$ and one from the scalar curvature of $h$. The crucial point is that the these two terms cancel each other in the limit, which leads to the mass formula for ALE Hermitian metrics.\par 
We work in the asymptotic holomorphic coordinates of lemma~\ref{lemma 2.4}. The Hermitian metric considered satisfies
\begin{equation}\label{eq:decay-k}
  g_{ij}-\delta_{ij}=O(r^{-q}),\qquad \partial_lg_{ij}=O(r^{-q-1})
\end{equation}
Let $h=v^{1/(m-1)}g=u^{2/(m-1)}g$ be its normalised Gauduchon representative. By theorem~\ref{Gaudmetric}, we have $v-1\in C^{1,\epsilon}_{-q}$, therefore $v-1=O(r^{-q})$ and $dv=O(r^{-q-1})$. This is stated in the ALE chart, but it also holds in the holomorphic coordinates at infinity, because the change of coordinates and its inverse have bounded derivatives as explained in the lemma~1.3 in \cite{HeinLebrun}. Since $u=\sqrt v$ and $u\to1$, we get
\begin{equation*}
  u-1=\frac{v-1}{u+1}=O(r^{-q}),\qquad du=\frac{dv}{2u}=O(r^{-q-1})
\end{equation*}
In the same way, $v^{1/(m-1)}-1$ is also $O(r^{-q})$ and its differential is $O(r^{-q-1})$. So the decay conditions \eqref{eq:decay-k} also hold for $h=v^{1/(m-1)}g$. Since $J$ is constant in the holomorphic coordinates at infinity, the decay conditions in \eqref{eq:decay-k} imply that $d\omega_g$ and $\theta_g$ are $O(r^{-q-1})$.\par 
One simple estimate will be used several times in the rest of this section. We spell it out once here. The area of $S_r/\Gamma$ is $O(r^{n-1})$, and $n-1-(2q+1)=-2\epsilon$. Therefore we have
\begin{equation}\label{eq:negligible}
  \int_{S_r/\Gamma}O(r^{-q})\cdot O(r^{-q-1})=O(r^{-2\epsilon})\longrightarrow0 \text{ as } r\rightarrow\infty
\end{equation}
Before we get into the proof of the mass formula for ALE Hermitian metrics, we would need two small lemmas.
\begin{lemma}\label{lem:finite-radius}
Let $h$ be a Gauduchon metric on $(M,J)$ that satisfies \eqref{eq:decay-k} in the asymptotic holomorphic coordinates. Then, for all large $r$, we have
\begin{align}\label{eq:finite-radius}
  &\int_{S_r/\Gamma}\bigl(\partial_ih_{ij}-\partial_jh_{ii}\bigr)\,\partial_j\righthalfcup dx\nonumber\\
  &=\int_{M_r}\Bigl(s_h+\frac12|d\omega_h|_h^2\Bigr)d\mathrm{v}_h
  -\frac{4\pi}{(m-1)!}\bigl\langle\iota^{-1}c_1^{BC}(M,J),[\omega_h^{m-1}]_A\bigr\rangle+O(r^{-2\epsilon})
\end{align}
\end{lemma}
\begin{proof}
Let $\rho:=-\frac12\log\det(2h_{j\bar l})$. As in the proof of proposition~\ref{proposition 1}, this is a function at infinity with $dd^c\rho=iF_{A^{\mathrm{Ch}}}$. Moreover the decay rates in \eqref{eq:decay-k} give us $\rho=O(r^{-q})$ and $d\rho=O(r^{-q-1})$.\par
We first show that
\begin{equation}\label{eq:prop-finite}
  \int_{S_r/\Gamma}\bigl(\partial_ih_{ij}-\partial_jh_{ii}\bigr)\,\partial_j\righthalfcup dx=\frac{2}{(m-1)!}\int_{S_r/\Gamma}d^c\rho\wedge\omega_h^{m-1}+O(r^{-2\epsilon})
\end{equation}
Notice that the proof of proposition~\ref{proposition 1} starts from the identity \eqref{eqn important}:
\begin{equation*}
  \int_{S_r/\Gamma}\sum_{i=1}^n\langle\psi_0,L_i\psi_0\rangle\,{*}e^i=0 ,
\end{equation*}
which holds for every large enough $r$. This equation splits into three parts. For a fixed $r$, these parts are as follows.
\begin{itemize}
  \item The part coming from the Levi--Civita connection is $\frac14 \int_{S_r/\Gamma}\bigl(\partial_ih_{ij}-\partial_jh_{ii}\bigr)\,\partial_j\righthalfcup dx+O(r^{-2\epsilon})$. To see this, take the orthonormal frame $e_i=\sum_j(h^{-1/2})_{ij}\,\partial_j$. It is compatible with $J$, because $J$ is constant in the asymptotic holomorphic coordinates and commutes with the matrix $(h_{ij})$. By \eqref{eq:decay-k} its connection forms are $w_{jl}(e_i)=\frac12(\partial_jh_{il}-\partial_lh_{ij})+O(r^{-2q-1})$. In this frame at infinity, Bartnik's computation \cite{Bartnik} is pointwise: the real part of the integrand is $\frac14(\partial_ih_{ij}-\partial_jh_{ii})\,\partial_j\righthalfcup dx+O(r^{-2q-1})$. The imaginary part integrates to zero, because the other two parts are real.
  \item The part coming from the Chern connection is $-\frac{1}{2(m-1)!}\int_{S_r/\Gamma}d^c\rho\wedge\omega_h^{m-1}$. This is explained in detail in the proof of proposition~\ref{proposition 1}.
  \item The term which involves the Lee form is equal to $\frac14\int_{S_r/\Gamma}{*}_h\theta_h=\frac14\int_{M_r}d\,{*}_h\theta_h$ and hence zero since $h$ is Gauduchon.
\end{itemize}
The three parts add up to zero, and this is exactly \eqref{eq:prop-finite}.\par 
Next we go to the proof of theorem~\ref{Gauduchon}. In the proof, we applied Stokes' theorem on $M_r$ and then took the limit $r\rightarrow\infty$ to get the mass formula. Before the limit was taken, equation \eqref{eq useful} reads
\begin{align*}
  2\pi\bigl\langle\iota^{-1}c_1^{BC}(M,J),[\omega_h^{m-1}]_A\bigr\rangle
  ={}&\frac{(m-1)!}{2}\int_{M_r}\Bigl(s_h+\frac12|d\omega_h|_h^2\Bigr)d\mathrm{v}_h\\
  &-\int_{S_r/\Gamma}d^c\rho\wedge\omega_h^{m-1}+\int_{S_r/\Gamma}\rho\,d^c\omega_h^{m-1}
\end{align*}
for every large $r$. Equation \eqref{eq:ddcv} applied to $h$ with $v\equiv1$ gives us: $d^c\omega_h^{m-1}=(m-1)!\,{*}_h\theta_h$. This is $O(r^{-q-1})$. Now multiply by $\frac{2}{(m-1)!}$ and insert \eqref{eq:prop-finite} to get the conclusion.
\end{proof}
Next we compare $h$ with $g$. In the formula presented in lemma~\ref{lem:finite-radius} for $h$, the conformal factor $u$ enters through $\int_{S_r/\Gamma}\bigl(\partial_ih_{ij}-\partial_jh_{ii}\bigr)\,\partial_j\righthalfcup dx$ and through $s_h$, and both times it leaves a boundary term. 
\begin{lemma}\label{lem:cancellation}
Put $a_m:=\frac{2(2m-1)}{m-1}$. For all large $r$ we have
\begin{align}\label{eq:cancellation}
  &\int_{S_r/\Gamma}\bigl(\partial_ih_{ij}-\partial_jh_{ii}\bigr)\,\partial_j\righthalfcup dx-\int_{M_r}s_h\,d\mathrm{v}_h\nonumber\\
  &=\int_{S_r/\Gamma}\bigl(\partial_ig_{ij}-\partial_jg_{ii}\bigr)\,\partial_j\righthalfcup dx-\int_{M_r}\bigl(u^2s_g+a_m|du|^2\bigr)d\mathrm{v}_g+O(r^{-2\epsilon})
\end{align}
\end{lemma}
\begin{proof}
We start by recalling the decay rates of $g$ and of $u=\sqrt v$ in our coordinates at infinity:
\begin{align*}
  g_{ij}&=\delta_{ij}+O(r^{-q}), \qquad \partial_lg_{ij}=O(r^{-q-1}) \\
  u&=1+O(r^{-q}), \qquad \partial_lu=O(r^{-q-1}) 
\end{align*}
Since $u\to1$ as $r\rightarrow\infty$, every fixed power of $u$ is also $1+O(r^{-q})$. We now apply the product rule of differentiation to $h_{ij}=u^{\frac{2}{m-1}}g_{ij}$ and write the size of each factor below it:
\begin{equation*}
  \partial_ih_{ij}-\partial_jh_{ii}
  =\underbrace{u^{\frac{2}{m-1}}}_{1+O(r^{-q})}\,
   \underbrace{\bigl(\partial_ig_{ij}-\partial_jg_{ii}\bigr)}_{O(r^{-q-1})}
  {}+\frac{2}{m-1}\,\underbrace{u^{\frac{2}{m-1}-1}}_{1+O(r^{-q})}\,
   \underbrace{\bigl(g_{ij}\,\partial_iu-g_{ii}\,\partial_ju\bigr)}_{-(n-1)\,\partial_ju\,+\,O(r^{-2q-1})}
\end{equation*}
For the decay of the last term, we have used $\delta_{ij}\,\partial_iu=\partial_ju$ and $\delta_{ii}=n$. Each error $O(r^{-q})$ gets multiplied with a derivative of size $O(r^{-q-1})$, so all the errors together form a term which is $O(r^{-2q-1})$. We conclude that
\begin{equation*}
  \partial_ih_{ij}-\partial_jh_{ii}=\partial_ig_{ij}-\partial_jg_{ii}-a_m\,\partial_ju+O(r^{-2q-1})
\end{equation*}
Now integrate this over $S_r/\Gamma$. The form $\partial_ju\,\partial_j\righthalfcup dx$ is the Euclidean Hodge star of $du$, and it differs from ${*_g}du$ by $O(r^{-2q-1})$. Now using \eqref{eq:negligible} we get
\begin{equation}\label{eq:flux-mass}
  \int_{S_r/\Gamma}\bigl(\partial_ih_{ij}-\partial_jh_{ii}\bigr)\,\partial_j\righthalfcup dx=\int_{S_r/\Gamma}\bigl(\partial_ig_{ij}-\partial_jg_{ii}\bigr)\,\partial_j\righthalfcup dx-a_m\int_{S_r/\Gamma}{*}du+O(r^{-2\epsilon})
\end{equation}
Next we look at the terms concerning the scalar curvatures. We have 
\[s_h=u^{-\frac{n+2}{n-2}}\bigl(a_m\,\Delta_gu+s_g\,u\bigr)\] 
and $d\mathrm{v}_h=u^{\frac{2n}{n-2}}d\mathrm{v}_g$. Thereafter, $s_h\,d\mathrm{v}_h=(u^2s+a_m\,u\,\Delta_gu)\,d\mathrm{v}_g$. Since $\Delta_g=d^*d$, integration by parts on $M_r$ gives us
\begin{equation}\label{eq:flux-scalar}
  \int_{M_r}s_h\,d\mathrm{v}_h=\int_{M_r}\bigl(u^2s_g+a_m|du|^2\bigr)d\mathrm{v}_g-a_m\int_{S_r/\Gamma}u\,{*}du 
\end{equation}
Now subtracting \eqref{eq:flux-scalar} from \eqref{eq:flux-mass}, we notice that the two boundary terms have the same coefficient $a_m$ but with opposite signs and hence together they give
\begin{equation*}
  \underbrace{-\,a_m\int_{S_r/\Gamma}{*}du}_{\text{from the mass of }h}
  \;+\;
  \underbrace{a_m\int_{S_r/\Gamma}u\,{*}du}_{\text{from the scalar curvature of }h}
  \;=\;a_m\int_{S_r/\Gamma}(u-1)\,{*}du\;=\;O(r^{-2\epsilon})
\end{equation*}
by \eqref{eq:negligible}, since $u-1=O(r^{-q})$ and $du=O(r^{-q-1})$. The desired formula \eqref{eq:cancellation} follows.
\end{proof}
\begin{proof}[Proof of theorem~\ref{thm:hermmass}]
Using the two lemmas proved above, we get 
\begin{align}\label{eq:after-cancellation}
&\int_{S_r/\Gamma}\bigl(\partial_ig_{ij}-\partial_jg_{ii}\bigr)\,\partial_j\righthalfcup dx\nonumber\\
&=\int_{M_r}\bigl(u^2s_g+a_m|du|_g^2\bigr)d\mathrm{v}_g+\frac12\int_{M_r}|d\omega_h|_h^2\,d\mathrm{v}_h-\frac{4\pi}{(m-1)!}\bigl\langle\iota^{-1}c_1^{BC}(M,J),[\omega_h^{m-1}]_A\bigr\rangle\nonumber\\
&\hspace{2 ex}+O(r^{-2\epsilon})
\end{align}
The term with $|d\omega_h|_h^2$ still needs to be rewritten through $g$. Since $\omega_h=u^{\frac{2}{m-1}}\omega$ we get $d\omega_h=u^{\frac{2}{m-1}}\bigl(d\omega+\frac{2}{m-1}\,d\log u\wedge\omega\bigr)$. On three-forms $|\cdot|_h^2=u^{-\frac{6}{m-1}}|\cdot|_g^2$ and $d\mathrm{v}_h=u^{\frac{2m}{m-1}}d\mathrm{v}_g$. Therefore we get
\begin{align*}
  |d\omega_h|_h^2\,d\mathrm{v}_h&=u^2\,\Bigl|d\omega+\frac{2}{m-1}\,d\log u\wedge\omega\Bigr|_g^2d\mathrm{v}_g\\
  &=\big(u^2|d\omega|_g^2+\frac{4u^2}{m-1}\langle d\omega,d\log u\wedge\omega\rangle_g+\frac{4u^2}{(m-1)^2}|d\log u\wedge\omega|_g^2\big)d\mathrm{v}_g\\
  &=\big(u^2|d\omega|_g^2+\frac{4u^2}{m-1}\langle \Lambda(d\omega),d\log u\rangle_g+\frac{4u^2}{(m-1)}|d\log u|_g^2\big)d\mathrm{v}_g\\
  &=\big(u^2|d\omega|_g^2+\frac{4u}{m-1}\langle \theta,du\rangle_g+\frac{4}{(m-1)}|du|_g^2\big)d\mathrm{v}_g
\end{align*}
To remove the mixed term $u\langle\theta,du\rangle$, we use that $h$ is Gauduchon, i.e., $d^*(dv+v\theta)=0$. Multiply this equation by $\log v$ and integrate by parts over $M_r$. Since $v=u^2$, we have \[\langle d\log v,dv+v\theta\rangle_g=4|du|_g^2+2u\langle\theta,du\rangle_g\] 
The integration by parts leads us to
\begin{equation*}
\int_{M_r}\bigl(4|du|_g^2+2u\langle\theta,du\rangle_g\bigr)d\mathrm{v}_g=\int_{S_r/\Gamma}\log v\,{*_g}(dv+v\theta)=O(r^{-2\epsilon})
\end{equation*}
by \eqref{eq:negligible}, since $\log v=O(r^{-q})$ and $dv+v\theta=O(r^{-q-1})$. So under the integral we may replace $u\langle\theta,du\rangle$ by $-2|du|^2$. Thus we finally end up with 
\begin{align*}
  &\int_{S_r/\Gamma}\bigl(\partial_ig_{ij}-\partial_jg_{ii}\bigr)\,\partial_j\righthalfcup dx\nonumber\\&=\int_{M_r}\Bigl(u^2\bigl(s_g+\tfrac12|d\omega|^2\bigr)+4|du|^2\Bigr)d\mathrm{v}_g-\frac{4\pi}{(m-1)!}\bigl\langle\iota^{-1}c_1^{BC}(M,J),[\omega_h^{m-1}]_A\bigr\rangle+O(r^{-2\epsilon})
\end{align*}
As we let $r\to\infty$, the left-hand side tends to $C_m\,\mathfrak{m}(M,g)$. On the right-hand side the integrand is in $L^1$, because $u$ is bounded, $s\in L^1$, and $|d\omega|^2$ and $|du|^2$ are $O(r^{-2q-2})$ with $2q+2=n+2\epsilon>n$. This proves the mass formula~\eqref{eq:hermmass}.
\end{proof}
\begin{proof}[Proof of theorem~\ref{Hermitian Penrose}] We are working with the normalised Gauduchon metric $h$ of $g$, and it has the decay \eqref{eq:decay-k}. Thereafter, the construction of the divisor $D=\sum_jn_jD_j$ and the computation of the topological term follow from the proof of theorem~\ref{Penrose Gauduchon}. We also have $\bigcup_j D_j\neq\varnothing$ whenever $(M,J)\neq\mathbb{C}^m$, and
\begin{equation*}
  -\bigl\langle\iota^{-1}c_1^{BC}(M,J),[\omega_h^{m-1}]_A\bigr\rangle
  =\sum_jn_j\int_{D_j}\omega_h^{m-1}
  =(m-1)!\sum_jn_j\int_{D_j}u^2\,dA_g 
\end{equation*}
For the last step recall that $\omega_h^{m-1}=u^2\omega_g^{m-1}$ and that $\omega^{m-1}=(m-1)!\,dA_g$ on a complex hypersurface, where $dA_g$ is the volume form induced by $g$. Therefore the mass formula \eqref{eq:hermmass} becomes
\begin{equation}\label{eq:mass-divisor}
  C_m\,\mathfrak{m}(M,g)=\int_M\Bigl(u^2\bigl(s+\tfrac12|d\omega|^2\bigr)+4|du|^2\Bigr)d\mathrm{v}_g+4\pi\sum_jn_j\int_{D_j}u^2\,dA_g .
\end{equation}
For $s\ge0$, the first integral in \eqref{eq:mass-divisor} is nonnegative and hence this proves the Penrose inequality promised in theorem~\ref{Hermitian Penrose}.\par 
Equality holds if and only if the first integral vanishes. Because we have $u>0$ and $s\ge0$, this means that $s\equiv0$, $d\omega\equiv0$ and $du\equiv0$. Moreover, $u\equiv1$ because $u\to1$ at infinity. Thus the equality case corresponds to $g$ being scalar-flat K\"ahler.
\end{proof}
\begin{proof}[Proof of theorem~\ref{Hermitian PMT}]
For $s\ge0$, both terms on the right-hand side of equation \eqref{eq:mass-divisor} are nonnegative, so $\mathfrak{m}(M,g)\geq 0$. If $\mathfrak{m}(M,g)=0$, then both terms vanish. This will imply $u\equiv 1,d\omega\equiv 0$, i.e., $g$ is K\"ahler. The theorem follows now from its K\"ahler counterpart theorem~5.2 in \cite{HeinLebrun}. 
\end{proof}

\printbibliography[
heading=bibintoc,
title={Bibliography}
]

%
%
%


%


\Addresses

\end{document}